\documentclass[a4paper,12pt]{article}
\usepackage{amsthm}
\usepackage{amsmath}
\usepackage{amssymb}
\usepackage{amsfonts}
\usepackage{latexsym}
\usepackage{mathrsfs}
\usepackage{mathtools}
\usepackage{xcolor}
\usepackage[T1]{fontenc}
\usepackage{bm}
\usepackage{enumitem}
\usepackage{titlesec}

\usepackage{arydshln}

\usepackage{hyperref}
\hypersetup{
setpagesize=false,
 bookmarksnumbered=true,
 bookmarksopen=true,
 colorlinks=false,
}

\renewcommand{\Re}{\operatorname{Re}}

\newcommand{\ci}{\mathrm{i}}
\newcommand{\ce}{\mathrm{e}}
\newcommand{\cd}{\mathrm{d}}
\newcommand{\supp}{\mathrm{supp\,}}

\newcommand{\bfh}{\mathbf{h}}
\newcommand{\bfH}{\mathbf{H}}
\newcommand{\bfmu}{\bm{\mu}}
\newcommand{\bfP}{\mathbf{P}}
\newcommand{\bfone}{\mathbf{1}}

\newcommand{\cA}{\mathcal{A}}

\DeclarePairedDelimiter{\abs}{\lvert}{\rvert} 
\DeclarePairedDelimiter{\norm}{\lVert}{\rVert} 
\DeclarePairedDelimiter{\rbra}{(}{)} 
\DeclarePairedDelimiter{\cbra}{\{}{\}} 
\DeclarePairedDelimiter{\sbra}{[}{]} 

\DeclareMathOperator{\Leb}{Leb}

\usepackage{enumitem}

\numberwithin{equation}{section}
\allowdisplaybreaks

\theoremstyle{plain}
\newtheorem{Thm}{Theorem}[section]
\newtheorem{Lem}[Thm]{Lemma}
\newtheorem{Prop}[Thm]{Proposition}
\newtheorem{Cor}[Thm]{Corollary}

\theoremstyle{definition}

\newtheorem{Rem}[Thm]{Remark}
\theoremstyle{remark}
\newtheorem{Eg}[Thm]{Example}

\theoremstyle{plain}
\newtheorem*{Thm*}{Theorem}
\newtheorem*{Lem*}{Lemma}
\newtheorem*{Prop*}{Proposition}
\newtheorem*{Cor*}{Corollary}
\newtheorem*{Conj*}{Conjecture}
\theoremstyle{definition}
\newtheorem*{Ass*}{Assumption}
\newtheorem*{Def*}{Definition}
\newtheorem*{Rem*}{Remark}
\theoremstyle{remark}
\newtheorem*{Eg*}{Example}

\title{ \textbf{On several properties of equilibrium measures for L\'{e}vy processes} }
\author{ Mingdong Zhao }
\date{}
\begin{document}
\maketitle

\begin{abstract}
We investigate certain properties of the equilibrium measures of compact subsets for one-dimensional L\'{e}vy processes, which were introduced by Iba--Rivero (2026+) as a renormalization of the capacity measures. In particular, we obtain the density of the equilibrium measures restricted to the interiors of the corresponding compact sets. We also prove that the renormalized resolvent characterizes the law of the L\'{e}vy process via the equilibrium measure. 

\end{abstract}

\section{Introduction} \label{Section.Intro}
Let $\rbra[\big]{X,\,\mathbb{P}_x}$ denote the canonical representation of a one-dimensional L\'{e}vy process starting from $x$ on the c\`{a}dl\`{a}g path space. By $\mathbb{P}_x[\cdot]$ we denote the expectation operator with respect to $\mathbb{P}_x$. We omit the subscript $x$ when $x=0$. Let $\varPsi$ denote the characteristic exponent:  
\begin{align}
\varPsi(\lambda)&\coloneqq-\log\mathbb{P}\sbra[\big]{\ce^{\ci \lambda X_1}}\notag\\
&=\frac{\sigma^2}{2}\lambda^2+\ci b\lambda+\int\rbra[\bigg]{1-\ce^{i\lambda y}+i\lambda y1_{\cbra{\abs{y}<1}}}\nu(\cd y),\quad\text{$ \lambda\in\mathbb{R}$}, \label{Psi} 
\end{align}
where $\sigma\ge 0$ and $b\in\mathbb{R}$ are constants and $\nu$, called the L\'{e}vy measure, is a measure on $\mathbb{R}$ with $\nu(\cbra{0})=0$ satisfying $\int 1\land \lambda^2 \,\nu(\cd \lambda)<\infty$. Let $R_q$, $q\ge0$ denote the $q$-resolvent operator: for $f\ge0$, 
\begin{align}
R_qf(x)\coloneqq \mathbb{P}_x\sbra[\Bigg]{\int_0^\infty \ce^{-qt}f\rbra[\big]{X_t}\cd t}, \quad x\in \mathbb{R}.
\end{align}
Let $T_B$ denote the hitting time of a Borel subset $B\subset\mathbb{R}$, i.e., $T_B\coloneqq\inf\cbra[\big]{t>0:\, X_t\in B}$. Let $r_q$, $q\ge0$ denote the $q$-resolvent density if it exists. It is known (see, e.g.~\cite[Theorem 42.5, 42.8 and Proposition 42.13]{Sato}) that, if $r_q$, $q\ge0$ exists, then for a nonempty $F_\sigma$ set $B$ and for any $q>0$, there exists a unique Radon measure $m_B^q$ which is supported on the closure $\overline{B}$ of $B$ such that 
\begin{align}
\mathbb{P}_x\sbra[\Big]{\ce^{-qT_B}}=\int r_q(y-x)m_B^q(\cd y), \quad x\in\mathbb{R}. \label{Laplace.T_B}
\end{align}
The measure $m_B^q$, $q>0$ is called the \textit{$q$-capacity measure} of $B$. Additionally, if $B$ is bounded and $X$ is transient, then the $0$-capacity measure of $B$, denoted by $m_B^0$, exists and satisfies $m_B^q\overset{w}{\rightarrow}m_B^0$ as $q\rightarrow0+$ and 
\begin{align}
\mathbb{P}_x\rbra[\big]{T_B<\infty}=\int r_0(y-x)m_B^0(\cd y) \quad \text{for $x\in\mathbb{R}$}. \label{transient.for.kappa=0}
\end{align} 
In the recurrent case, we have $r_0(x)=\infty$ for $x\in\mathbb{R}$ (see Section~\ref{Section.Pre}), so renormalization is required. 

In this paper, we consider the following assumption~\ref{ass.A}:
\begin{enumerate}[label=\textbf{(A)}]
	\item \label{ass.A}
		For every $ q > 0 $, it holds that
		\begin{align}
			\int_0^{\infty} \frac{ 1 }{\abs[\big]{ q + \varPsi \rbra[\big]{ \lambda } } }  \, \cd \lambda < \infty \notag.
		\end{align}  
\end{enumerate}
Under~\ref{ass.A}, the function $r_q$ exists and is finite for each $q>0$. Moreover, Takeda--Yano~\cite{Takeda-Yano} proved that the \textit{renormalized zero resolvent} $h$ exists and is finite (see Section~\ref{Section.Pre}): 
\begin{align}
	h(x)\coloneqq\lim_{q\rightarrow0+}h_q(x),\quad h_q(x) \coloneqq r_q\rbra[\big]{0} - r_q\rbra[\big]{-x},\quad x\in\mathbb{R},
\end{align}
Iba--Rivero~\cite{Iba-Rivero} proved that, for a nonempty compact set $B$, the measures $\mu_B^q\coloneqq r_q(0)m_B^q$, $q>0$ satisfy 
\begin{align}
\mu_B^q\overset{w}{\rightarrow}\mu_B \quad \text{and}\quad r_q(0)\rbra[\Big]{\mu_B^q(B)-1}\rightarrow k(B)\in[0,\infty)\quad\text{as $q\rightarrow0+$},
\end{align} 
for some finite measure $\mu_B$ supported on $B$ called the \textit{equilibrium measure} of $B$ and some constant $k(B)$ called the \textit{Robin constant} of $B$. For $x\in\mathbb{R}$ and $q>0$, let 
\begin{align}
\varphi_B^q(x)\coloneqq r_q(0)\rbra[\Big]{1-\mathbb{P}_x\sbra[\Big]{\ce^{-qT_B}}}.\label{phi_B^q}
\end{align}
They also showed that $\varphi_B(x)\coloneqq\lim_{q\rightarrow0+}\varphi_B^q(x)$ exists for $x\in\mathbb{R}$, and the pair $(\mu_B,k(B))$ satisfies the following (unique) expression (see Section~\ref{Section.Pre}): 
\begin{align}
\varphi_B(x) = \int h(x-y)\mu_B (\cd y) - k(B), \quad x\in\mathbb{R}.
\end{align} 
In the transient case, we call the total mass $C(B)\coloneqq m_B^0(B)$ the \textit{capacity} of $B$. For $B\subset D$, we have $C(B)\le C(D)$, see, e.g.,~\cite[Proposition 42.12]{Sato}. 
 
Let $\hat{\mathbb{P}}$ denote the law of the dual process $\hat{X}=-X$ under $\mathbb{P}$. The pair $(\mu_B,\,k(B))$ has been computed explicitly for several cases in~\cite{Iba-Rivero}. For a singleton $B=\cbra{b}$, we have $\mu_B=\delta_b$ and $k(B)=0$. Consider a strictly $\alpha$-stable L\'{e}vy process with index $\alpha\in(1,\,2)$ and the skewness parameter $\rho=\mathbb{P}\rbra[\big]{X_1\ge0}$ and $\Re\varPsi(\lambda)=\abs{\lambda}^\alpha$, where $\Re\varPsi$ denotes the real part of $\varPsi$. If $1-\frac{1}{\alpha}<\rho<\frac{1}{\alpha}$, then the equilibrium measure of the interval $[a,\,b]$ ($a<b$) is concentrated on the interior of the interval and has a density of the form
\begin{align}
&\mu_{\sbra{a,\,b}}(\cd y)=\frac{(b-a)^{\alpha -1}}{B(1-\hat{\rho}\alpha,\,1-\rho\alpha)}(b-y)^{-\rho\alpha}(y-a)^{-\hat{\rho}\alpha} 1_{(a,\,b)} \cd y,\notag\\
&k([a,b])= -\frac{(b-a)^{\alpha -1}\pi\cos\rbra[\big]{\pi\alpha\rbra{\rho-\frac{1}{2}}}}{\Gamma(\alpha)\sin(\pi\alpha)B(1-\hat{\rho}\alpha,\,1-\rho\alpha)},
\end{align}
where $\Gamma$ is the Gamma function, $B(\cdot,\,\cdot)$ is the Beta function and $\hat{\rho}=\hat{\mathbb{P}}\rbra[\big]{X_1\ge0}$. In~\cite{Iba-Rivero}, they also computed $\mu_B$ in the case when $X$ is a recurrent spectrally negative L\'{e}vy process and $B=[a,\,b]$ ($a<b$): we have $\mu_B=\delta_b$ when $m^2=\mathbb{P}\sbra[\big]{{X_1}^2}=\infty$; when $m^2<\infty$, we have the following expression:
\begin{align}
\mu_B(\cd y)= &\,\,\frac{\sigma^2}{2m^2}\delta_a(\cd y)+ \frac{1}{m^2}\rbra[\bigg]{\int_{-\infty}^{a-y} \nu\rbra[\big]{(-\infty,\,x)}\cd x} \bfone_{(a,b)}(y)\cd y \notag\\
&\,\,+ \rbra[\bigg]{\frac{1}{2}+\frac{1}{2m^2}\int_{\rbra{-\infty,\,a-b}} (a-b-x)^2 \nu(\cd x)} \delta_b(\cd y),
\end{align}
where $\frac{1}{2}\sigma^2$ is the Gaussian coefficient; see Eq.~\eqref{Psi}. It is worth noting that, in both cases, the equilibrium measure is absolutely continuous with respect to Lebesgue measure on the interior of the interval.

Let us now state our main results. Let $B$ be a nonempty compact subset of $\mathbb{R}$. 
For the hitting distribution of $B$, we will prove the following relation between $X$ and its dual process: 
\begin{Prop}\label{symme.main}
Assume that~\ref{ass.A} holds and let $B$ be a nonempty compact set. Then for $x$, $y\in\mathbb{R}$, it holds that
\begin{align}
\mathbb{P}_x\sbra[\Big]{h\rbra[\big]{X_{T_{B}}-y};\,T_{B}<\infty}+\varphi_{B}(x)=\hat{\mathbb{P}}_y\sbra[\Big]{\hat{h}\rbra[\big]{X_{T_{B}}-x},\,T_{B}<\infty}+\hat{\varphi}_{B}(y).
\end{align}
\end{Prop}
The proof of Proposition~\ref{symme.main} will be given firstly in Propositions~\ref{finite.set.h.not.0} and~\ref{finite.set.h.has.0} when $B$ is a finite set and then extended in Proposition~\ref{propeties.of.mu_B} by using the weak continuity of the equilibrium measures given in Theorem~\ref{convergence.of.mu_B}. 

We also obtain a simple relation between $B$ and another nonempty compact set $D$ with $B\subset D$: 
\begin{Prop}\label{relat.main}
Assume that~\ref{ass.A} holds. Let $B$ and $D$ be nonempty compact sets with $B\subset D$. Then it holds that
\begin{align}
\mu_B (\cd y)=\int \hat{\mathbb{P}}_x\rbra[\big]{X_{T_B}\in \cd y,\,\,T_B<\infty}\mu_D(\cd x). 
\end{align}
\end{Prop}
The proof of Proposition~\ref{relat.main} is given in Proposition~\ref{mu_B.mu_D}. 

The following result is about the density of the equilibrium measure $\mu_B$ restricted to the interior $\mathring{B}$ of $B$. Let $\Leb$ denote the Lebesgue measure. 

\begin{Thm}\label{Thm.main.density}
Assume that~\ref{ass.A} holds. Then for any compact set $B$ with $\mathring{B}\neq\emptyset$ and for any Borel subset $C\subset \mathring{B}$, it holds that 
\begin{align}
\mu_B(C)=&\,\,\int\varphi_B(x)\nu(x-C)\,\cd x\notag\\
=&\int_C\rbra[\bigg]{\int\varphi_B(x+y)\nu(\cd y)}\,\cd x.
\end{align}
\end{Thm}
Theorem~\ref{Thm.main.density} will be proved in Section~\ref{Proof.of.density}. 

Let $g_B^q$ denote the \textit{$q$-Green function} of $B^c$ for $q>0$ (see Section~\ref{Green.function}). We obtain an expression of the \textit{Green function} $g_B\coloneqq\lim_{q\rightarrow0+}g_B^q$ in terms of $\varphi_B$: 
\begin{Prop}\label{repre.gB}
Assume that~\ref{ass.A} holds and let $B$ be a nonempty compact set. Then for $x$, $y\in\mathbb{R}$, it holds that 
\begin{align}
g_B(x,\,y)=\varphi_B(x)-h(x-y)+\mathbb{P}_x\sbra[\big]{h(X_{T_B}-y);\,T_B<\infty}, \quad x,\,y\in\mathbb{R}.
\end{align}
\end{Prop}
The proof of Proposition~\ref{repre.gB} is given in Proposition~\ref{expression.of.g_B}. 

Let $\hat{\cA}$ denote the infinitesimal generator of the dual process $\rbra[\big]{\hat{X},\,\mathbb{P}}\overset{d}{=}\rbra[\big]{X,\,\hat{\mathbb{P}}}$. We will prove in Proposition~\ref{Dynkin.formula} that Dynkin's formula for $T_B$ holds under~\ref{ass.A}: for $x\in\mathbb{R}$ and $f$ belonging to some suitable class, we have
\begin{align}
\mathbb{P}_x\sbra[\big]{f\rbra[\big]{X_{T_B}};\,T_B<\infty}-f(x)=\int g_B(x,\,y)\cA f(y)\cd y=\mathbb{P}_x\sbra[\bigg]{\int_0^{T_B}\cA f(X_t)\cd t}. \label{Intro.D.F}
\end{align}
Let $B_1$, $B_2$ be nonempty compact sets. Then by using Dynkin's formula for $T_{B_i}$, $i=1$, $2$, we will prove in Proposition~\ref{difference.mu_B_i.A} that
\begin{align}
\int f(y)\mu_{B_1}(\cd y)-\int f(y)\mu_{B_2}(\cd y)=\int \rbra[\big]{\varphi_{B_1}(y)-\varphi_{B_2}(y)}\hat{\cA}f(y)\,\cd y. \label{eq.defernce}
\end{align}
As an application of Eq.~\eqref{eq.defernce}, we have the following result. Another application can be found in Corollary~\ref{weak.P_x}. 
\begin{Thm}\label{Thm.character.by.h}
Assume that the L\'{e}vy processes $X$ and $Y$ both satisfy~\ref{ass.A} and their corresponding renormalized zero resolvents coincide. Then $X\overset{d}{=}Y$.
\end{Thm}
Theorem~\ref{Thm.character.by.h} will be proved in Section~\ref{Proof.of.character}. 

The remainder of this paper is organized as follows. In Section~\ref{Section.Pre}, we recall several properties of L\'{e}vy processes. In Section~\ref{Propeties.mu}, we prove the weak continuity of the equilibrium measures with respect to an increasing or decreasing sequence of sets. As an application, we prove some useful properties by computing the equilibrium measure of a finite set in Sections~\ref{finite.set.case} and~\ref{general.set.case}. In Section~\ref{Green.function}, we obtain an explicit expression of the Green function for an open set with compact complement. Moreover, we prove Dynkin's formula for the hitting time of compact sets. In Section~\ref{Proof.of.density}, we prove Theorem~\ref{Thm.main.density}. In Section~\ref{Proof.of.character}, we prove Theorem~\ref{Thm.character.by.h}. 

\subsection{Acknowledgements} 
The author is deeply grateful to Professor Kouji Yano for his continuous support and valuable suggestions that improved the manuscript. The author would also like to thank Kohki Iba for his helpful comments.

\section{Preliminaries}\label{Section.Pre}
Let $T_y\coloneqq T_{\cbra{y}}$ and $\Re z$ denote the real part of $z\in\mathbb{C}$. Let $L^1(\mu)$ denote the class of integrable functions with respect to a measure $\mu$. Recall that $\varPsi$ denotes the characteristic exponent, $R_q$ denotes the $q$-resolvent operator and $r_q$ denotes the $q$-resolvent density for $q\ge0$. $X$ is said to be recurrent if $R_01_{(-\epsilon,\epsilon)}(0)=\infty$ for any $\epsilon>0$ and is said to be transient if $R_01_C(0)<\infty$ for any compact set $C$. 
Under Assumption~\ref{ass.A}, the resolvent densities satisfy the following: 

\begin{Prop}\label{Prop.r_q}
Assume that ~\ref{ass.A} holds. The following assertions hold.
\begin{enumerate}
\item
For $q>0$, the resolvent density $r_q$ exists, is continuous and is bounded. 
\item 
For $q>0$ and $x$, $y\in\mathbb{R}$, it holds that 
\begin{align}
\mathbb{P}_x\sbra[\Big]{\ce^{-qT_y}}=\frac{r_q(y-x)}{r_q(0)}\quad\text{and}\quad r_q(x)=\frac{1}{2\pi}\int_{-\infty}^\infty \frac{\ce^{-\ci\lambda x}}{q+\varPsi(\lambda)}\,\cd \lambda. 
\end{align}
\item
It holds that $\Re\varPsi(\lambda)>0$ for $\lambda\neq0$. Moreover, the following hold:
\begin{align}
\int_0^\infty \frac{1\land \lambda^2}{\abs[\big]{\varPsi(\lambda)}}\,\cd \lambda<\infty\quad\text{and}\quad \lim_{q\rightarrow0+}qr_q(0)=0. 
\end{align}
\item 
$X$ is recurrent if and only if $r_0(0)=\infty$. 
\end{enumerate}
\end{Prop} 
For the proof of assertion $(i)$, see, e.g.,~\cite[Theorem II.16 and 19]{Bertoin}.  In Claim $(ii)$, the Laplace transform of $T_y$ follows from~\cite[Corollary II.18]{Bertoin} and the expression of $r_q$, $q>0$ can be proved by the Fourier inversion formula and~\cite[Proposition I.9]{Bertoin}. Claim $(iii)$ is quoted from~\cite[Lemma 15.5]{Tsukada}. For the proof of Claim $(iv)$, see, e.g.,~\cite[Theorem I.17]{Bertoin}.

\subsection{The renormalized zero resolvent}
Recall that the renormalized zero resolvent is defined by $h(x)\coloneqq h_0(x)\coloneqq\lim_{q\rightarrow0+}h_q(x)$, where $h_q(x) \coloneqq r_q\rbra[\big]{0} - r_q\rbra[\big]{-x}$, $q>0$, $x\in\mathbb{R}$. These functions have the following properties (see~\cite[Theorem 1.1, 1.2, 9.1 and 9.2]{Takeda-Yano}).
\begin{Prop}\label{Prop.h}
Assume that~\ref{ass.A} holds. Then the following assertions hold: 
\begin{enumerate}
\item
$h_q$ converges to $h$ uniformly on compacts as $q\rightarrow0+$. 
\item
$h$ is continuous on $\mathbb{R}$. In the transient case, $h(x)=r_0(0)\mathbb{P}_x\rbra[\big]{T_0=\infty}$. 
\item
$h$ and $h_q$ ($q>0$) are both subadditive on $\mathbb{R}$. 
\item
Let $m^2\coloneqq\mathbb{P}\sbra{{X_1}^2}\in(0,\infty]$. In the recurrent case, we have
\begin{align}
\lim_{y\rightarrow\pm\infty}\frac{h(y)}{y}=\pm\frac{1}{m^2}\quad\text{and}\quad\lim_{y\rightarrow\pm\infty}\rbra[\big]{h(x+y)-h(y)}=\pm\frac{x}{m^2} \quad\text{for $x\in\mathbb{R}$}.
\end{align}
In the transient case, we have
\begin{align}
\lim_{y\rightarrow\pm\infty}\rbra[\big]{h(x+y)-h(y)}=0 \quad\text{for $x\in\mathbb{R}$}. 
\end{align}
\end{enumerate}
\end{Prop}
The renormalized zero resolvent has been computed explicitly for several L\'{e}vy processes. For instance, for standard Brownian motion, $h$ is the absolute value function (i.e., $h(x)=\abs{x}$); see, e.g., Example 5.1 of~\cite{Takeda-Yano}.  For the strictly $\alpha$-stable L\'{e}vy process with $\alpha\in(1,2)$, there exist $c_\pm\ge0$ with $c_++c_->0$ such that $h(\pm x)=c_\pm x^{\alpha-1}$ for $x\ge0$; see~\cite[Section 5]{Yano2013}. 

The following inequality is useful. 
\begin{Lem}\label{bdd.of.h}
Assume that~\ref{ass.A} holds. Then there exists a constant $C_h>0$ such that 
\begin{align}
{\sup_{q\ge0}}\,\,\rbra[\big]{h_q(x)+h_{q}(-x)}\le C_h \rbra[\big]{x^2+1} \quad  x\in\mathbb{R}. \label{useful.inequ.h_q}
\end{align}
\end{Lem}
\begin{proof}
Note that $h_q(x)+h_q(-x)=\frac{2}{\pi}\int_0^\infty\Re\rbra[\big]{\frac{1-\cos\lambda x}{q+\varPsi(\lambda)}}\,\cd \lambda$. Hence, since $\Re\rbra[\big]{\frac{1}{q+\varPsi(\lambda)}}\le\frac{1}{\abs{q+\varPsi(\lambda)}}$ and $\Re\varPsi(\lambda)\ge0$, we have 
\begin{align}
h_q(x)+h_q(-x)\le\frac{2}{\pi}\int_0^\infty\frac{1-\cos\lambda x}{\abs{\varPsi(\lambda)}}\,\cd \lambda\le\frac{4}{\pi}\int_0^\infty \frac{1\land\lambda^2}{\abs{\varPsi(\lambda)}}\,\cd \lambda\cdot\rbra{x^2+1}. 
\end{align}
Now by $(iii)$ of Proposition~\ref{Prop.r_q}, we can take $C_h=\max\cbra[\big]{\frac{4}{\pi}\int_0^\infty\frac{1\land\lambda^2}{\abs{\varPsi(\lambda)}}\,\cd \lambda,\,1}$ such that Eq.~\eqref{useful.inequ.h_q} holds. 
\end{proof}

\subsection{The equilibrium measures of compact sets}
Recall that $\mu_B^q\coloneqq r_q(0)m_B^q$ and $\varphi_B^q(x)\coloneqq r_q(0)\rbra[\big]{1-\mathbb{P}_x\sbra[\big]{\ce^{-qT_B}}}$ for $q>0$ and a nonempty compact set $B$, where $m_B^q$ is the $q$-capacity measure of $B$. In the transient case, the $0$-capacity measure $m_B^0$ exists and the capacity $C(B)\coloneqq m_B^0(B)<\infty$. 

The following theorem is due to~\cite[Theorem 1.2 and Section 5]{Iba-Rivero} and~\cite{Iba2501.02776}. 
\begin{Thm}[\cite{Iba-Rivero},~\cite{Iba2501.02776}]\label{Existence.of.mu_B}
Assume that~\ref{ass.A} holds. Let $B$ be a nonempty compact set. 
\begin{enumerate}
\item
$\mu_B\coloneqq\mathrm{w}$-$\lim_{q\rightarrow0+}\mu_B^q$ exists and satisfies $\mu_B( B^c)=0$. In particular, $\mu_B(B)=1$ in the recurrent case and $\mu_B = r_0(0)m_B^0$ in the transient case. 
\item
$\varphi_B(x)\coloneqq\lim_{q\rightarrow0+}\varphi_B^q(x)$ and $k(B)\coloneqq\lim_{q\rightarrow0+}r_q(0)\rbra[\big]{\mu_B^q(B)-1}$ both exist and are finite. Moreover, for $x\in\mathbb{R}$ and $z\in B$, it holds that 
\begin{align}
\varphi_B(x) &= h(x-z) -\mathbb{P}_x\sbra[\big]{h\rbra[\big]{X_{T_B}-z};\,T_B<\infty} \notag\\
&= \int h(x-y)\mu_B(\cd y) - k(B).\label{fundamental.identity}
\end{align}
In particular, it holds that $\varphi_B(x) = r_0(0)\mathbb{P}_x\rbra[\big]{T_B=\infty}$ and $k(B)=r_0(0)^2C(B)-r_0(0)$ in the transient case. 
\item
If there exist some $k\in\mathbb{R}$ and a finite measure $\mu$ with compact support, such that 
\begin{align}
\text{for any $x\in\mathbb{R}$,}\quad\text{$\varphi_B(x) =\int h(x-y)\mu(\cd y) - k$} \notag
\end{align}
holds, then $\mu=\mu_B$ and $k=k(B)$.
\end{enumerate}
\end{Thm}
In~\cite[Section 5]{Iba-Rivero}, the authors showed the existence of $\mu_B$ under the following assumptions: the process $X$ is transient and is not a compound Poisson process, and the point $0$ is regular for itself. Note that by $(iii)$ of Proposition~\ref{Prop.r_q} and $(iii)$ of Proposition~\ref{Prop.of.hitting.time}, we see that~\ref{ass.A} is a stronger assumption. 

For a compact set $B$ with $B\neq\emptyset$, by Eq.~\eqref{phi_B^q}, we obtain $\mathbb{P}_x\rbra{T_B<\infty}=1-r_0(0)^{-1}\varphi_B(x)$. Hence $\mathbb{P}_x\rbra{T_B<\infty}=1$ holds in the recurrent case, and the fact that $r_q(x)\rightarrow\infty$ as $q\rightarrow0+$ can be obtained by considering the case where $B$ is a singleton set.

\subsection{Some properties of hitting time}
Recall that $T_B\coloneqq\inf\cbra[\big]{t>0:\,X_t\in B}$ is the hitting time of Borel subset $B$. An $F_\sigma$ set is defined as the union of a countable number of closed subsets of $\mathbb{R}$. It is known that for an $F_\sigma$ set $B$, the hitting time of $B$ is a stopping time (see, e.g.,~\cite[Theorem 40.13]{Sato}). 
\begin{Prop}\label{Prop.of.hitting.time}
The hitting time has the following properties: 
\begin{enumerate}
\item
Let $B_n$, $n\in\mathbb{N}$ be an increasing sequence of nonempty $F_\sigma$ sets and $B=\bigcup_n B_n$. Then $T_{B_n}\downarrow T_B$ as $n\rightarrow\infty$. Moreover, $X_{T_{B_n}}1_{\cbra{T_{B_n}<\infty}}\rightarrow X_{T_B}1_{\cbra{T_B<\infty}}$ almost surely as $n\rightarrow\infty$. 
\item
Let $B_n$, $n\in\mathbb{N}$ be a decreasing sequence of nonempty closed sets and $B=\bigcap_n B_n$. Assume that~\ref{ass.A} holds. Then we have $T_{B_n}\uparrow T_B$ on $\cbra{T_B<\infty}$ as $n\rightarrow\infty$. Moreover, $X_{T_{B_n}}\rightarrow X_{T_B}$ on $\cbra{T_B<\infty}$ almost surely as $n\rightarrow\infty$.  
\item
Under Assumption~\ref{ass.A}, $\mathbb{P}\rbra[\big]{T_0=0}=1$. 
\item
Under Assumption~\ref{ass.A}, $T_B=T_{\overline{B}}$ holds almost surely for any nonempty $F_\sigma$ set $B$.

\end{enumerate}
\end{Prop}
\begin{proof}
By the definition of the hitting time, $T_{B_n}$, $n\in\mathbb{N}$ is monotone whenever $B_n$, $n\in\mathbb{N}$ is monotone sequence of $F_\sigma$ sets. Hence there exists a stopping time $T$ such that $T_{B_n}$ converges to $T$ monotonically. 

Assertion $(i)$ follows from the fact that the L\'{e}vy process is a.s. right-continuous. Since $T_{B_n}\downarrow T$ and $1_{\cbra{T_{B_n}<\infty}}\uparrow1_{\cbra{T<\infty}}$ as $n\rightarrow\infty$, we have $X_{T_{B_n}}1_{\cbra{T_{B_n}<\infty}}\rightarrow X_{T}1_{\cbra{T<\infty}}$. Let us show that $T=T_B$. Suppose that $T\neq T_B$. Since $T_B < T$, we can take $t\in (T_B,\,T)$ such that $X_t\in B$. For each $n\in\mathbb{N}$, $t<T_{B_n}$ holds and then we see $X_t\notin \bigcup_nB_n=B$, which contradicts the fact that $X_t\in B$. Hence we have $T=T_B$. 

Assertion $(ii)$ follows from $(iii)$ and the fact that the L\'{e}vy process is quasi-left-continuous (see, e.g.,~\cite[Theorem 40.12]{Sato}). 
For the details, note that we have $T_{B_n}\uparrow T$ and $T_{B_n}<\infty$ on $\cbra[\big]{T<\infty}$ for $n\in\mathbb{N}$. Hence $X_{T_{B_n}}\rightarrow X_{T}$ on $\cbra[\big]{T<\infty}$. Let us show that $T=T_B$ on $\cbra[\big]{T_B<\infty}$ under Assumption~\ref{ass.A}. Suppose that $T\neq T_B$. Note that $T < T_B$ and $T<\infty$ hold. 
Since $B_n$ is closed and $T_{B_n}\le T_B$, we have $X_{T_{B_n}}\in B_n$ for $n\in\mathbb{N}$. Thus by quasi-left-continuity, we obtain $X_T=\lim_{n\rightarrow\infty}X_{T_{B_n}}\in\bigcap_n B_n=B$. Note that $T>0$ implies $T_B\le T$, which contradicts the fact that $T<T_B$. Also note that $T=0$ contradicts the fact that $T<T_B$, since $X_0\in B$ implies $T_B\le T_{X_0}=0$ by $(iii)$ and hence $T_B=T_{X_0}=0$. Hence we have $T=T_B$.

Assume that~\ref{ass.A} holds. Let us prove $(iii)$. Note that by $(ii)$ of Proposition~\ref{Prop.r_q}, the Laplace transform of $T_0$ implies that $\mathbb{P}\sbra[\big]{\ce^{-qT_0}}=1$ for $q>0$. Hence $\mathbb{P}\rbra{T_0=0}=1$, which proves $(iii)$. 

To prove $(iv)$, note that, for $y\in\overline{B}$, we can take $y_n\in B$, $n\in\mathbb{N}$ such that $y_n\rightarrow y$ as $n\rightarrow\infty$. By continuity of $r_q$, $q>0$, we have
\begin{align}
\mathbb{P}_y\sbra[\Big]{\ce^{-qT_B}} \ge \mathbb{P}_y\sbra[\Big]{\ce^{-qT_{y_n}}}=\frac{r_q(y_n-y)}{r_q(0)}\underset{n\rightarrow\infty}{\rightarrow}\frac{r_q(0)}{r_q(0)}=1, \quad \text{where}\,\, q>0. 
\end{align}
Hence $\mathbb{P}_y\rbra[\big]{T_B=0}=1$ for $y\in\overline{B}$. Now, for arbitrary $x\in\mathbb{R}$, we have by the strong Markov property 
\begin{align}
\mathbb{P}_x\rbra[\big]{T_B>T_{\overline{B}}}=\mathbb{P}_x\rbra[\Big]{\mathbb{P}_{X_{T_{\overline{B}}}}\rbra[\big]{T_B>0};\,T_{\overline{B}}<\infty} = 0. 
\end{align}
Thus since $B\subset\overline{B}$, we obtain $T_{\overline{B}}=T_B$. 
\end{proof}
Consequently, since $\varphi_B^q(x)\le r_q(0)\rbra[\big]{1-\mathbb{P}_x\sbra[\big]{\ce^{-qT_x}}}=0$ holds for $q>0$ and $x\in B$, we have 
\begin{align}
\varphi_B(x)=0 \quad\text{for $x\in B$}. \label{phi_B(B)={0}}
\end{align}
Under Assumption~\ref{ass.A}, note that by $(iv)$ and the uniqueness of $q$-capacity $m_B^q$ of a bounded $F_\sigma$ set $B$ for $q>0$, $\varphi_B^q(x)=\varphi_{\overline{B}}^q(x)$ and $m_B^q=m_{\overline{B}}^q$ hold for every $x\in\mathbb{R}$ and $q>0$. Hence by Theorem~\ref{Existence.of.mu_B}, for every bounded $F_\sigma$ set $B$, the corresponding quantities in Theorem~\ref{Existence.of.mu_B} exist and coincide with those for $\overline{B}$. 

\subsection{The zero points of the renormalized zero resolvent}
Note that $h(0)=0$ holds by $h_q(0)=0$ ($q>0$). The renormalized zero resolvent also has the following property: 
\begin{Prop}\label{zero.of.h}
Assume that~\ref{ass.A} holds. Then the renormalized zero resolvent has zeros only in the following three cases: 
\begin{align}
h(x)\begin{cases} >0\quad(x\neq0),\\=0\quad(x=0),\end{cases}
\text{or}\quad h(x)\begin{cases} >0\quad(x>0),\\=0\quad(x\le0),\end{cases}
\text{or}\quad h(x)\begin{cases} >0\quad(x<0),\\=0\quad(x\ge0).\end{cases}
\end{align}
\end{Prop}

On page 3189 of~\cite{Takeda2024}, the author states that Proposition~\ref{zero.of.h} holds in the recurrent case. For completeness of the paper, we give a proof of Proposition~\ref{zero.of.h}. 
Note that the renormalized zero resolvent $h$ is an invariant function for the process killed at ${0}$; see~\cite[Theorem 2.2]{Panti2017}; see also~\cite[Theorem 1.1]{Yano2010}.
\begin{Lem}\label{invariant.h}
Assume that~\ref{ass.A} holds. Then we have 
\begin{align}
\mathbb{P}_x\sbra[\big]{h(X_t);\,T_0>t}=h(x),\quad t\ge0,\,\, x\in\mathbb{R}.\label{eq.invariant.h}
\end{align}
\end{Lem}
\begin{proof}
In the recurrent case, the proof follows from~\cite[Theorem 1.4]{Takeda-Yano} with $f(x)=1_{\cbra{x=0}}$. 
In the transient case, note that by (ii) of Proposition~\ref{Prop.h} and the Markov property, we have
\begin{align}
\mathbb{P}_x\sbra[\big]{h(X_t);\,T_0>t}=r_0(0)\mathbb{P}_x\sbra[\big]{\mathbb{P}_{X_t}\rbra[\big]{T_0=\infty};\,T_0>t}
=r_0(0)\mathbb{P}_x\rbra[\big]{T_0=\infty}=h(x).
\end{align}
Hence Eq.~\eqref{eq.invariant.h} holds.
\end{proof}
Set $\mathcal{H}\coloneqq\cbra{x\in\mathbb{R}:\,h(x)=0}$. Note that $\mathcal{H}\neq\mathbb{R}$, since the following holds (see, e.g.,~\cite[$(i)$ of Lemma 3.3]{Takeda-Yano}):
\begin{align}
h(x)+h(-x)=\frac{2}{\pi}\int_0^\infty \Re\rbra[\bigg]{\frac{1-\cos\lambda x}{\varPsi(\lambda)}}\cd \lambda, \quad x\in\mathbb{R}.
\end{align}
Let us prove that $\mathcal{H}=\cbra{0}$, $(-\infty,\,0]$ or $[0,\,\infty)$.

\begin{proof}[Proof of Proposition~\ref{zero.of.h}]
Note that $0\in \mathcal{H}$ and $\mathcal{H}$ is closed. If $x\in\mathcal{H}$, by Eq.~\eqref{eq.invariant.h}, we have that $\mathbb{P}_x\rbra[\big]{X_t\in\mathcal{H}^c,\,T_0>t}=0$ holds for all $t\ge0$. Hence, observing that $\cbra{T_{\mathcal{H}^c}<T_0}=\bigcup_{t\in\mathbb{Q}\cap(0,\,\infty)}\cbra[\big]{X_t\in\mathcal{H}^c,\,T_0>t}$, we obtain $\mathbb{P}_x\rbra{T_{\mathcal{H}^c}<T_0}=0$. On the other hand, by $(iii)$ and $(iv)$ of Proposition~\ref{Prop.of.hitting.time} we have that $\mathbb{P}_x\rbra{T_{\mathcal{H}^c}=T_{\overline{\mathcal{H}^c}}\le T_x=0}=1$ for $x\in\overline{\mathcal{H}^c}$. Hence for $x\in\mathcal{H}\cap\overline{\mathcal{H}^c}=\partial\mathcal{H}$, $\mathbb{P}_x\rbra{0=T_{\mathcal{H}^c}<T_0}=0$ and then $x=0$. Thus $\partial\mathcal{H}=\cbra{0}$. Let $M=\sup \mathcal{H}$. Note that $M>0$ implies $M=\infty$, since $M\in\partial \mathcal{H}$ if $M<\infty$. Hence $\sup \mathcal{H}\in\cbra{0,\,\infty}$. Similarly, we have $\inf \mathcal{H}\in\cbra{-\infty,\,0}$. Hence $\mathcal{H}=\cbra{0}$, $(-\infty,\,0]$ or $[0,\,\infty)$. This completes the proof. 
\end{proof}
Note that if $\mathbb{P}_x\rbra{T_{\mathcal{H}^c}<T_0}=0$ holds, then we have $\mathbb{P}_x\rbra[\big]{X_t\in\mathcal{H}^c,\,T_0>t}=0$ for $t\ge0$ almost everywhere and hence $h(x)=0$. Thus, we obtain 
\begin{align}
\mathcal{H}=\cbra[\big]{x\in\mathbb{R}:\,\mathbb{P}_x\rbra{T_{\mathcal{H}^c}<T_0}=0}.
\end{align}  
\begin{Rem}
Let $\varPhi_B\coloneqq\cbra{x\in\mathbb{R}:\,\varphi_B(x)=0}$. We have $B\subset\varPhi_B$.  The set $\varPhi_B$ is important when analyzing the problem conditioning to avoid the set $B$ (see, e.g.,~\cite{Iba2501.02776}). If the function $\varphi_B$ is an invariant function for the process killed at $B$, then arguments similar to those used for $\mathcal{H}$ show that $\partial\varPhi_B\subset B$, $\sup \varPhi_B\in\cbra{\sup B,\,\infty}$ and $\inf \varPhi_B\in\cbra{-\infty,\,\inf B}$. Actually, the function $\varphi_B$ is an invariant function for the process killed at $B$ in the recurrent case; see~\cite[Theorem 1.3]{Iba2501.02776}. Indeed, the invariance of $\varphi_B$ holds even in the transient case under~\ref{ass.A}: 
by the Markov property and (ii) of Proposition~\ref{Existence.of.mu_B}, we have
\begin{align}
\mathbb{P}_x\sbra[\big]{\varphi_B(X_t);\,T_B>t}=&r_0(0)\mathbb{P}_x\sbra[\big]{\mathbb{P}_{X_t}\rbra[\big]{T_B=\infty};\,T_B>t}\notag\\
=&r_0(0)\mathbb{P}_x\rbra[\big]{T_B=\infty}\notag\\
=&\varphi_B(x).
\end{align}
\end{Rem}

\subsection{The infinitesimal generator $\cA$}
Let $\norm{f}_\infty\coloneqq\sup_{x\in\mathbb{R}}\abs{f(x)}$. Let $L^1\coloneqq L^1(\Leb)$. Let $C_0$ denote the space of continuous functions on $\mathbb{R}$ which vanish at infinity. By the independence and stationarity of increments, the transition operators $(P_t)_{t\ge0}$ of a one-dimensional L\'{e}vy process form a Feller semigroup and the resolvent operators $R_q=\int_0^\infty\ce^{-qt}P_t\,\cd t$, $q>0$ satisfy the following properties (see, e.g.,~\cite[Theorem 17.4 and 17.6]{Kallenberg}).
\begin{Prop}\label{R_q.A}
The following assertions hold: 
\begin{enumerate}
\item
The operator $R_q:C_0\rightarrow C_0$ is injective and, for $f\in C_0$, we have $\norm{R_qf}_\infty\le\frac{1}{q}\norm{f}_\infty$ for $q>0$.
\item
The range $R_qC_0$ does not depend upon $q>0$ and is dense in $C_0$. Moreover, the resolvent equation holds: 
\begin{align}
R_p-R_q=(q-p)R_pR_q,\quad p,\,\,q>0. 
\end{align}
\item
The operator $q-R_q^{-1}$, which is defined on its domain $\mathcal{D}(\cA)\coloneqq R_1C_0$, does not depend upon $q>0$. Moreover, if we define the operator $\cA\coloneqq q-R_q^{-1}$ on $\mathcal{D}(\cA)$, then for $f\in\mathcal{D}(\cA)$, it holds that $\norm[\big]{\frac{1}{t}\rbra[\big]{P_tf-f} -\cA f}_\infty\rightarrow0$ as $t\rightarrow0+$.
\end{enumerate}
\end{Prop}
The operator $\cA$ is called the (infinitesimal) generator of $X$. 
Let $\mathcal{F}f(\lambda)\coloneqq\int\ce^{\ci\lambda x}f(x)\,\cd x$, $\lambda\in\mathbb{R}$ denote the Fourier transform of an integrable function $f$.  
\begin{Prop}\label{Prop.of.E}
The set $E\coloneqq\cbra[\big]{f\in\mathcal{D}(\cA):\,f,\,\cA f\in L^1}$ has the following properties: 
\begin{enumerate}
\item
$E=\bigcup_{q>0}R_q\rbra[\big]{C_0\cap L^1}=R_1\rbra[\big]{C_0\cap L^1}$.
\item
$\mathcal{F}\sbra{\cA f}=-\hat{\varPsi}\mathcal{F}\sbra{f}$ for $f\in E$. 
\item
Assume that~\ref{ass.A} holds. Then for $f\in E$, we have $\norm{R_q\cA f+f}_\infty\rightarrow 0$ as $q\rightarrow0+$. 
\end{enumerate}
\end{Prop}
\begin{proof}
Note that, for $f\in E$ and $u_q=qf-\cA f$, $q>0$, we have $u_q\in C_0\cap L^1$ and $f=R_qu_q$. Thus $E\subset \bigcup_{q>0}R_q\rbra[\big]{C_0\cap L^1}$. Also note that, by the resolvent equation, for $u\in C_0\cap L^1$ and $q>0$, it holds that
\begin{align}
R_q u = R_1\sbra[\big]{u-(q-1)R_qu} \quad \text{and}\quad R_qu\in C_0\cap L^1.
\end{align}
Hence we have $\bigcup_{q>0}R_q\rbra[\big]{C_0\cap L^1}\subset R_1\rbra[\big]{C_0\cap L^1}$. Let $u\in C_0\cap L^1$. By the definition of $\mathcal{D}(\cA)$, we have $R_1u\in \mathcal{D}(\cA)$. Also by
\begin{align}
\int R_1\abs[\big]{u}(x)\cd x = \mathbb{P}\sbra[\bigg]{\int_0^\infty \ce^{-t}\rbra[\Big]{\int \abs[\big]{u(x+X_t)}\cd x}\cd t}=\int \abs[\big]{u(x)}\cd x<\infty\label{integrable.R_1u} 
\end{align}
and $\cA R_1 u = R_1 u - u$, we obtain $R_1 u\in E$. This proves $R_1\rbra[\big]{C_0\cap L^1}\subset E$. Thus $(i)$ holds. 

To show $(ii)$, let $f\in E$ and take $u\in C_0\cap L^1$ which satisfies $\cA f=f-u$ and $f=R_1u$. Then by~\eqref{integrable.R_1u} and Fubini's theorem, we have for $\lambda\in\mathbb{R}$ 
\begin{align}
\mathcal{F}f(\lambda)=\mathbb{P}\sbra[\bigg]{\int \ce^{-t}\rbra[\Big]{\int e^{\ci\lambda x}u(x+X_t)\cd x}\cd t}=\frac{1}{1+\hat{\varPsi}(\lambda)}\mathcal{F}u(\lambda).
\end{align}
Hence by $\mathcal{F}\sbra{\cA f}=\mathcal{F}f-\mathcal{F}u$ we obtain $\mathcal{F}\sbra{\cA f}=-\hat{\varPsi}\mathcal{F}f$. 

Assume that~\ref{ass.A} holds. Then $r_q(x)\le r_q(0)$ and $\lim_{q\rightarrow0+}qr_q(0)=0$ follow from $(i)$ and $(iii)$ of Proposition~\ref{Prop.r_q}. For $f\in E$, fix $u\in C_0\cap L^1$ such that $f=R_1 u$ and $\cA f = f-u$. By the resolvent equation, we have  
\begin{align}
\norm[\big]{R_q\cA f+f}_\infty=&\,\,\norm[\big]{R_qR_1u-R_qu+R_1u}_\infty\notag\\
\le&\,\,\frac{1}{1-q}\rbra[\big]{q\norm[\big]{R_qu}_\infty+q\norm[\big]{u}_\infty}\notag\\\le&\,\,\frac{1}{1-q}\rbra[\big]{qr_q(0)\int\abs{u(x)}\cd x+q\norm[\big]{u}_\infty} \quad\text{for $q\in(0,\,1)$.}
\end{align}
The last inequality holds since $\abs{R_qu(x)}\le\int r_q(y-x)\abs{u(y)}\cd y\le r_q(0)\int\abs{u(y)}\cd y$. Thus $(iii)$ holds. 
\end{proof}

Let $\mathcal{S}$ denote the class of rapidly decreasing functions on $\mathbb{R}$. It is known that $\mathcal{S}\subset\mathcal{D}(\cA)$ for every L\'{e}vy process. Moreover, for $f\in\mathcal{S}$, it holds that (for details, see, e.g.,~\cite[Theorem 31.5]{Sato}) 
\begin{align}
\cA f(x)=\frac{\sigma^2}{2}f''(x)-bf'(x)+\int\rbra[\Big]{f(x+y)-f(x)-yf'(x)1_{\cbra{\abs{y}<1}}}\nu(\cd y),\quad x\in\mathbb{R},
\end{align}
where $\sigma$, $b$, and $\nu$ satisfy Eq.~\eqref{Psi}. 
The generator $\cA$ on $\mathcal{S}$ has the following properties: 
\begin{Lem}\label{A_X=A_Y.hA}
The following assertions hold.  
\begin{enumerate}
\item 
$\mathcal{S}\subset E$.
\item
Assume that $\cA=\cA'$ on $\mathcal{S}$, where $\cA'$ is the generator of another L\'{e}vy process $Y$. Then $X\overset{d}{=}Y$.
\item
Assume that $\mathbb{P}\sbra[\big]{\abs{X_1}}<\infty$. Then $\int\abs[\big]{x\cA f(x)}\cd x <\infty$ holds for $f\in \mathcal{S}$. 
\end{enumerate}
\end{Lem}
\begin{proof}
Note that for $f\in\mathcal{S}$ and $x\in\mathbb{R}$, we have 
\begin{align}
\cA f(x)=&\,\,\frac{\sigma^2}{2}f''(x)-bf'(x)+\int_{\cbra{\abs{y}\ge1}} \rbra[\big]{f(x+y)-f(x)}\nu(\cd y)\notag\\
&\,\,+\int_{\cbra{\abs{y}<1}}y^2\rbra[\bigg]{\int_0^1t\rbra[\Big]{\int_0^1f''(x + tsy)\cd s}\cd t}\nu(\cd y).
\end{align}
Hence, since $\int 1\land \lambda^2\,\nu(\cd \lambda)<\infty$, and by Fubini's theorem, we obtain
\begin{align}
\int \abs[\big]{\cA f(x)}\cd x\le&\,\,\frac{\sigma^2}{2}\int \abs{f''(x)}\cd x+\abs{b}\int \abs{f'(x)}\cd x+2\nu\rbra[\big]{\cbra{\abs{y}\ge1}} \int \abs{f(x)}\cd x  \notag\\
&\,\,+\frac{1}{2}\int_{\cbra{\abs{y}<1}}y^2\nu(\cd y) \int \abs{f''(x)}\cd x\notag\\
<&\,\,\infty.
\end{align}
This proves $(i)$. Let $\varPsi_X$ and $\varPsi_Y$ denote the characteristic exponent of $X$ and $Y$, respectively. Then if $\cA f= \cA' f$ for each $f\in\mathcal{S}$, by $(ii)$ of Proposition~\ref{Prop.of.E} we obtain $\varPsi_X=\varPsi_Y$. This proves $(ii)$. 
To show $(iii)$, note that $\mathbb{P}\sbra[\big]{\abs{X_1}}<\infty$ holds if and only if $\int_{\abs{x}>1} \abs{x} \nu (\cd x)<\infty$; see, e.g.,~\cite[Theorem 25.3 and 25.4]{Sato}. Now for $f\in\mathcal{S}$ and $x\in\mathbb{R}$ we have 
\begin{align}
\abs{x\cA f(x)}\le&\,\, \frac{\sigma^2}{2}\abs{xf''(x)} + \abs{b}\abs{xf'(x)}+ \abs{xf(x)} \nu\rbra[\big]{(-1,\,1)^c}\notag\\
&\,\,+\int_{\cbra{\abs{y}\ge1}} \rbra{\abs{x+y}+\abs{y}}\abs{f(x+y)}\nu(\cd y)\notag\\
&\,\,+\int_{\cbra{\abs{y}<1}}y^2\rbra[\bigg]{\int_0^1t\rbra[\Big]{\int_0^1\rbra{\abs{x+tsy}+\abs{tsy}}\abs{f''(x + tsy)}\cd s}\cd t}\nu(\cd y).
\end{align}
Thus, by Fubini's theorem, we obtain the integrability of $x\cA f(x)$, $x\in\mathbb{R}$.  
\end{proof}

\section{Weak continuity of the equilibrium measures}\label{Propeties.mu}
When we consider the weak continuity of some finite measures with bounded support, the following lemma is useful. Lemma~\ref{weak.convergence.criteria} shows that for every sequence of finite measures which are uniformly bounded and supported on a compact set, the weak convergence of measures holds if the convergence holds in $\mathcal{S}$. It is known, by Prohorov's theorem, that such a sequence is weakly sequentially compact; that is, any subsequence has a convergent further subsequence; see, e.g.,~\cite[Corollary 13.30]{Klenke}. Let $\mathcal{F}\mu(\lambda)\coloneqq\int\ce^{\ci\lambda x}\,\mu(\cd x)$, $\lambda\in\mathbb{R}$ denote the Fourier transform of a finite measure $\mu$.
\begin{Lem}\label{weak.convergence.criteria}
Let $B\subset\mathbb{R}$ be a nonempty compact set. Assume that $\mu$ and $\mu_n$, $n\in\mathbb{N}$ are finite measures with $\mu_n(B^c)=0$, $\mu(B^c)=0$ and $\sup_{n\in\mathbb{N}}\mu_n(B)<\infty$. Assume, in addition, that for every $f\in\mathcal{S}$, we have $\int f\cd\mu_n$ converges to $\int f\cd\mu$ as $n\rightarrow\infty$. Then $\mu_n\overset{w}{\rightarrow}\mu$.
\end{Lem}
\begin{proof}
By Prohorov's theorem, for every subsequence of $\cbra{\mu_n}_{n\in\mathbb{N}}$, there exists a further subsequence $\cbra{\mu_{k_n}}_{n\in\mathbb{N}}$ such that $\mu_{k_n}\overset{w}{\rightarrow}\mu'$. It is enough to show that $\mu'=\mu$ for every convergent subsequence. Let $f\in\mathcal{S}$. By $\mathcal{S}\subset C_0$, we have $\int f\cd\mu=\int f\cd\mu'$. 
Then by Fubini's theorem, it holds that 
\begin{align}
\mathcal{F}f\mathcal{F}\mu'=\mathcal{F}\sbra[\bigg]{\int f(\cdot-x)\mu'(\cd x)}=\mathcal{F}\sbra[\bigg]{\int f(\cdot-x)\mu(\cd x)}=\mathcal{F}f\mathcal{F}\mu.
\end{align}
Thus $\mathcal{F}\mu'=\mathcal{F}\mu$, which implies $\mu=\mu'$. 
\end{proof}
Let us assume that~\ref{ass.A} holds. Let $B_n\subset\mathbb{R}$, $n\in\mathbb{N}$ be increasing nonempty compact sets. Assume that $B \coloneqq \overline{\bigcup_nB_n}$ is compact. Then by Proposition~\ref{Prop.of.hitting.time}, it holds that $X_{T_{B_n}}1_{\cbra{T_{B_n}<\infty}}\overset{d}{\rightarrow}X_{T_{B}}1_{\cbra{T_{B}<\infty}}$ and $1_{\cbra{T_{B_n}=\infty}}\rightarrow1_{\cbra{T_{B}=\infty}}$. Hence, for $z\in B_1$ and $x\in \mathbb{R}$, we have 
\begin{align}
\varphi_{B_n}(x)&=h(x-z)-\mathbb{P}_x\sbra[\big]{h\rbra[\big]{X_{T_{B_n}}-z};\,T_{B_n}<\infty} \notag\\
&\underset{n\rightarrow\infty}{\longrightarrow} h(x-z) -\mathbb{P}_x\sbra[\big]{h\rbra[\big]{X_{T_B}-z};\,T_B<\infty}\notag\\
&=\varphi_B(x). 
\end{align}
Recall that $\hat{\cA}$ is the infinitesimal generator of the dual process $\rbra{\hat{X},\,\mathbb{P}}\overset{d}{=}\rbra{X,\,\hat{\mathbb{P}}}$. Let $\hat{E}=\cbra[\big]{f\in\mathscr{D}(\hat{\cA}):\,f,\,\hat{\cA}f\in L^1}$. We also have the following result: 
\begin{Thm}\label{convergence.of.mu_B}
Let $B$ be a nonempty compact set. Then the following assertions hold. 
\begin{enumerate} 
\item
For $f\in \hat{E}$ and $z\in B$, it holds that 
\begin{align}
\int f(y) \mu_B(\cd y) = f(z) - \int \mathbb{P}_x\sbra[\big]{h(X_{T_B}-z),\,T_B<\infty}\hat{\cA}f(x)\cd x. 
\end{align}
\item
Let $B_n$, $n\in\mathbb{N}$ be an increasing sequence of nonempty compact sets with $B=\overline{\bigcup_nB_n}$. Then, as $n\rightarrow\infty$, we have 
\begin{align}
\mu_{B_n}\overset{w}{\rightarrow} \mu_B,\quad k(B_n)\rightarrow k(B),\quad \varphi_{B_n}(x)\rightarrow\varphi_{B}(x). 
\end{align}
\item
Assume that $X$ is recurrent. Let $B_n$, $n\in\mathbb{N}$ be a decreasing sequence of nonempty compact sets with $B=\bigcap_nB_n$. Then the convergences in $(ii)$ remain valid.
\end{enumerate}
\end{Thm}
Recall that, for $q>0$, 
\begin{align}\varphi_B^q(x)=r_q(0)\rbra[\Big]{1-\mathbb{P}_x\sbra[\big]{\ce^{-qT_B}}}=r_q(0)-\int r_q(y-x)\mu^q_B(\cd y),\quad x\in\mathbb{R}, 
\end{align}
and $\mu^q$ is a finite measure which is supported on $B$ and satisfies $\mu^q_B\overset{w}{\rightarrow}\mu_B$ as $q\rightarrow0+$. 
\begin{proof}
Let us prove $(i)$. 
Let $f\in \hat{E}$. By Proposition~\ref{Prop.of.E}, we have $\int\hat{\cA}f(y)\cd y = 0$. Since $\hat{R}_q\hat{\cA}f\in C_0$ holds for $q>0$, we obtain by Fubini's theorem that
\begin{align}
\int \varphi_B^q(y)\hat{\cA}f(y)\,\cd y = -\int\hat{R}_q\hat{\cA}f(y)\mu_B^q(\cd y),\quad q>0.
\end{align}
Since $\norm[\big]{\hat{R}_q\hat{\cA}f+f}_\infty\underset{q\rightarrow0+}{\longrightarrow}0$ and $f\in C_0$, we see 
\begin{align}
&\,\,\abs[\bigg]{\int\hat{R}_q\hat{\cA}f(y)\mu_B^q(\cd y)+\int f(y)\mu_B(\cd y)}\notag\\
\le&\,\,\abs[\bigg]{\int\rbra[\big]{\hat{R}_q\hat{\cA}f(y)+f(y)}\mu_B^q(\cd y)}+\abs[\bigg]{\int f(y)\mu_B(\cd y)-\int f(y)\mu_B^q(\cd y)}\notag\\
\le&\,\,\norm[\big]{\hat{R}_q\hat{\cA}f+f}_\infty \mu_B^q(B) +\abs[\bigg]{\int f(y)\mu_B(\cd y)-\int f(y)\mu_B^q(\cd y)}\notag\\
\rightarrow&\,\,0\quad\text{as}\,\,q\rightarrow0+. 
\end{align}
Hence $\int \varphi_B^q(y)\hat{\cA}f(y)\,\cd y\rightarrow \int f(y)\mu_B(\cd y)$ as $q\rightarrow0+$. 
On the other hand, consider the $q$-Green function $g_B^q(x,\,y)\coloneqq r_q(y-x)-\mathbb{P}_x\sbra[\big]{\ce^{-qT_B}r_q\rbra[\big]{y-X_{T_B}}}$, $x$, $y\in\mathbb{R}$ for $q>0$. 
Note that $g_B^q(x,\,z)=0$ holds for $x\in\mathbb{R}$, $q>0$ and $z\in B$ (see Section~\ref{Green.function}). Hence $\varphi_B^q(x)=\varphi_B^q(x)-g_B^q(x,\,z)=h_q(x-z)-\mathbb{P}_x\sbra[\big]{\ce^{-qT_B}h_q\rbra[\big]{X_{T_B}-z}}$ holds for $x\in\mathbb{R}$, $q>0$ and $z\in B$. Then we have 
\begin{align}
\int \varphi_B^q(y)\hat{\cA}f(y)\,\cd y =& -\hat{R}_q\hat{\cA}f(z) - \int \mathbb{P}_y\sbra[\Big]{\ce^{-qT_B}h_q\rbra[\big]{X_{T_B}-z}} \hat{\cA}f(y)\,\cd y. \label{proof.3.1.(i).01}
\end{align}
Note that as $q\rightarrow0+$, $h_q$ converges to $h$ uniformly on compacts. Hence, since $B$ is compact, it holds that $\mathbb{P}_y\sbra[\big]{\ce^{-qT_B}h_q\rbra[\big]{X_{T_B}-z}}\rightarrow\mathbb{P}_y\sbra[\big]{h\rbra[\big]{X_{T_B}-z};\,T_B<\infty}$ as $q\rightarrow0+$ for every $y\in\mathbb{R}$. Also note that, by Lemma~\ref{bdd.of.h}, we have for each $q>0$, 
\begin{align}
\sup_{y\in\mathbb{R}}\mathbb{P}_y\sbra[\Big]{\ce^{-qT_B}h_q\rbra[\big]{X_{T_B}-z}} \le C_h \rbra[\Big]{1+\sup_{\omega\in B}(\omega-z)^2}<\infty, 
\end{align}
where $C_h$ is defined in Lemma~\ref{bdd.of.h}. Hence by $f\in \hat{E}$ and~\eqref{proof.3.1.(i).01}, we have for $z\in B$ that 
\begin{align}
\int \varphi_B^q(y)\hat{\cA}f(y)\,\cd y 
\rightarrow f(z) - \int \mathbb{P}_y\sbra[\Big]{h\rbra[\big]{X_{T_B}-z};\,T_B<\infty} \hat{\cA}f(y)\,\cd y\quad\text{as $q\rightarrow0+$}.
\end{align}
Thus we obtain $(i)$. 

Let us prove $(ii)$ and $(iii)$. Note that the convergence of $\cbra{\mu_{B_n}}_{n\in\mathbb{N}}$ and $\cbra{\varphi_{B_n}(x)}_{n\in\mathbb{N}}$ implies that $\cbra{k(B_n)}_{n\in\mathbb{N}}$ converges by Eq.~\eqref{fundamental.identity}. Also note that $\mathbb{P}_x\rbra[\big]{T_B<\infty}=1-{r_0(0)}^{-1}\varphi_B(x)=1$ ($x\in\mathbb{R}$) holds in the recurrent case. Thus, by $(i)$ and $(ii)$ of Proposition~\ref{Prop.of.hitting.time}, in both cases of $(ii)$ and $(iii)$ we have that $X_{T_{B_n}}1_{\cbra{T_{B_n}<\infty}}\overset{d}{\rightarrow}X_{T_{B}}1_{\cbra{T_{B}<\infty}}$ as $n\rightarrow\infty$. Note that $1_{\cbra{T_{B_n}=\infty}}\rightarrow1_{\cbra{T_{B}=\infty}}$ holds in the case $(ii)$. 
Let $z\in \bigcap_n B_n$ and $y\in\mathbb{R}$. Then we have 
\begin{align}
\mathbb{P}_y\sbra[\Big]{h\rbra[\big]{X_{T_{B_n}}-z};\,T_{B_n}<\infty}\rightarrow\mathbb{P}_y\sbra[\Big]{h\rbra[\big]{X_{T_B}-z};\,T_B<\infty}\quad\text{as $n\rightarrow\infty$}.
\end{align}
This implies that, for $x\in\mathbb{R}$, $\varphi_{B_n}(x)\rightarrow\varphi_B(x)$ holds as $n\rightarrow\infty$. By Lemma~\ref{bdd.of.h}, we have
\begin{align}
\sup_{y\in\mathbb{R},\,n\in\mathbb{N}}\mathbb{P}_y\sbra[\Big]{h\rbra[\big]{X_{T_{B_n}}-z};\,T_{B_n}<\infty} \le C_h\rbra[\Big]{1+\sup_{\omega\in B'}(\omega-z)^2}<\infty,
\end{align}
where $B'=\overline{\bigcup_nB_n}$. 
Hence, by $(i)$ and the dominated convergence theorem, for each $f\in \hat{E}$, it holds that $\int f\cd\mu_{B_n}\rightarrow\int f\cd\mu_{B}$ as $n\rightarrow\infty$. Now, $\mu_{B_n}\overset{w}{\rightarrow}\mu_B$ follows from $\mathcal{S}\subset\hat{E}$ and Lemma~\ref{weak.convergence.criteria} by noting that 
\begin{align}
\sup_{n\in\mathbb{N}}\mu_{B_n}(\mathbb{R})
\begin{cases}
=1\quad&\text{in the recurrent case},\\
\le r_0(0) C \Big(\overline{\bigcup_nB_n}\Big)<\infty \quad&\text{in the transient case}.
\end{cases}
\end{align}
\end{proof}

\section{Several properties of $\mu_B$ when $B$ is a finite set}\label{finite.set.case}
Assume that Assumption~\ref{ass.A} holds throughout this section. For every nonempty compact subset $B\subset \mathbb{R}$, by the axiom of choice, there always exists an increasing sequence $\cbra[\big]{B_n}_{n\in\mathbb{N}}$ of finite subsets such that $B=\overline{\bigcup_nB_n}$. Hence it is worthwhile to consider the equilibrium measures of a finite set. 

Let $B_n\coloneqq\cbra{b_1,\,b_2\,\ldots,\,b_n}\subset\mathbb{R}$, $n\in\mathbb{N}$. Set 
\begin{align}
\begin{aligned}
&\bfH_n=\begin{pmatrix}
0 & h(b_1-b_2) & \cdots & h(b_1-b_n)\\
h(b_2-b_1) & 0 & \cdots & h(b_2-b_n)\\
\vdots & \vdots & \ddots & \vdots\\
h(b_n-b_1) & h(b_n-b_2) & \cdots & 0 
\end{pmatrix},\quad
\bfh_x^n=\begin{pmatrix}
h(x-b_1)\\
h(x-b_2)\\
\vdots\\
h(x-b_n)
\end{pmatrix}, 
\\
&\bfmu_n=\begin{pmatrix}
\mu_{B_n}(\cbra{b_1})\\
\mu_{B_n}(\cbra{b_2})\\
\vdots\\
\mu_{B_n}(\cbra{b_n})
\end{pmatrix}, \quad
\bfP_x^n=\begin{pmatrix}
\mathbb{P}_x\rbra[\big]{T_{B_n}=T_{b_1}<\infty}\\
\mathbb{P}_x\rbra[\big]{T_{B_n}=T_{b_2}<\infty}\\
\vdots\\
\mathbb{P}_x\rbra[\big]{T_{B_n}=T_{b_n}<\infty}
\end{pmatrix},\quad
\bfone_n = \begin{pmatrix}
1\\1\\\vdots\\1\end{pmatrix}.
\end{aligned}\label{definition.of.matrix}
\end{align}
Let $F^\top\coloneqq(f_{j\,i})$ denote the transpose of a matrix $F=(f_{i\,j})$. By $h(x)=\hat{h}(-x)$, $x\in\mathbb{R}$ we have $\bfH_n={\rbra[\big]{{\bfh_{b_j}^n}^\top}_{j=1}^n}=\rbra[\big]{{\hat{\bfh}_{b_1}^n},\,{\hat{\bfh}_{b_2}^n,\ldots,{\hat{\bfh}_{b_n}^n}}}={\hat{\bfH}_n}{}^\top$. 

For $n=1$, from $\varphi_{B_1}(x)=h(x-b_1)$, we obtain that $\bfmu_1=\mu_{B_1}(\cbra{b_1})=1$ and $k(B_1)=0$. By $(ii)$ of Proposition~\ref{Prop.r_q}, we also have $\bfP_x^1=\mathbb{P}_x\rbra[\big]{T_{b_1}<\infty}=1-{r_0(0)}^{-1}h(x-b_1)$. In the case $n\ge2$, the situation depends on the set of zeros of $h$. 
Recall that $C(B)=m_B^0(B)$ is the capacity of $B$ in the transient case and $\mathcal{H}=\cbra{x\in\mathbb{R}:\,h(x)=0}$. Note that $\varphi_{B_n}$ can be rewritten as follows: for $x\in\mathbb{R}$, 
\begin{align}
\varphi_{B_n}(x)=h(x-b_j)-\sum_{i=1}^n\mathbb{P}_x\rbra[\big]{T_{B_n}=T_{b_i}<\infty}h(b_i-b_j),\quad j=1,\,2,\,\ldots,\,n,
\end{align}
and
\begin{align}
\varphi_{B_n}(x)=\sum_{j=1}^n h(x-b_j)\mu_{B_n}(\cbra{b_j})-k(B_n)={\bfh_x^n}^\top\bfmu_n-k(B_n).
\end{align}
Hence, we have 
\begin{align}
\begin{aligned}
&\varphi_{B_n}(x){\bfone_n}={\bfh_x^n}-\hat{\bfH}_n\bfP_x^n,\quad\text{and}\quad\bfH_n\bfmu_n=k(B_n)\bfone_n. 
\end{aligned}\label{H_n.phi_B_n}
\end{align}

\subsection{In the case $\mathcal{H}=(-\infty,\,0]$ or $\mathcal{H}=[0,\,\infty)$}
Let $\bfH_n^u\coloneqq\rbra[\big]{h(b_{i}-b_{j+1})}_{i,\,j=1}^{n-1}$ and $\bfH_n^l\coloneqq\rbra[\big]{h(b_{i+1}-b_{j})}_{i,\,j=1}^{n-1}$. Note that $\bfH_n^l{}^\top=\hat{\bfH}_n^u$ and $\bfH_n^u{}^\top=\hat{\bfH}_n^l$ hold. 
Assuming $b_1<b_2<\ldots<b_n$, we have 
\begin{align}
\bfH_n^u=\begin{pmatrix}
h(b_1-b_2) & \cdots & h(b_1-b_n)\\
 & \ddots & \vdots\\
0 &  & h(b_{n-1}-b_n)
\end{pmatrix} \notag
\end{align}
when $\mathcal{H}=[0,\,\infty)$, and 
\begin{align}
\bfH_n^l=\begin{pmatrix}
h(b_2-b_1) &  & 0\\
\vdots & \ddots & \\
h(b_n-b_1) & \cdots & h(b_n-b_{n-1})
\end{pmatrix}\notag
\end{align}
when $\mathcal{H}=(-\infty,\,0]$. 

In the case $\mathcal{H}=(-\infty,\,0]$ or $\mathcal{H}=[0,\,\infty)$, the measure $\mu_{B_n}$ is a Dirac measure. Moreover, the hitting distribution of $B_n$ can be expressed in terms of $\bfH_n^l$ and $\bfH_n^u$ in the case $\mathcal{H}=(-\infty,\,0]$ or $\mathcal{H}=[0,\,\infty)$, respectively. 
\begin{Prop}\label{finite.set.h.has.0}
Let $n\ge2$ and $b_1<b_2<\ldots<b_n$. If $\mathcal{H}=(-\infty,\,0]$ (resp. $\mathcal{H}=[0,\,\infty)$), then $\bfH_n^l$ (resp.  $\bfH_n^u$) is invertible and $k(B_n)=\hat{k}(B_n)=0$. Moreover, the following assertions hold: 
\begin{enumerate}
\item
Let $m\coloneqq\inf B_n=b_1$ and $M\coloneqq\sup B_n=b_n$. For $x\in\mathbb{R}$, it holds that 
\begin{align}
\varphi_{B_n}(x)=\begin{cases}
h(x-M) ,\quad\text{when $\mathcal{H}=(-\infty,\,0]$},\\
h(x-m) ,\quad\text{when $\mathcal{H}=[0,\,\infty)$}
\end{cases}
\end{align}
and
\begin{align}
\mu_{B_n}=\begin{cases}
\delta_M ,\quad\text{when $\mathcal{H}=(-\infty,\,0]$},\\
\delta_m ,\quad\text{when $\mathcal{H}=[0,\,\infty)$}.
\end{cases}
\end{align}
\item
Let $x\in\mathbb{R}$. When $\mathcal{H}=(-\infty,\,0]$, it holds that
\begin{align}
\rbra[\Big]{\mathbb{P}_x\rbra[\big]{T_{B_n}=T_{b_{j+1}}<\infty}}_{j=1}^{n-1}{} = {\hat{\bfH}_n^u}{}^{-1}\rbra[\Big]{h(x-b_j)-h(x-M)}_{j=1}^{n-1}.
\end{align}
When $\mathcal{H}=[0,\,\infty)$, it holds that 
\begin{align}
\rbra[\Big]{\mathbb{P}_x\rbra[\big]{T_{B_n}=T_{b_{j}}<\infty}}_{j=1}^{n-1} = {\hat{\bfH}_n^l}{}^{-1} \rbra[\Big]{h(x-b_{j+1})-h(x-m)}_{j=1}^{n-1} .
\end{align} 
\item
When $\mathcal{H}=(-\infty,\,0]$ or $\mathcal{H}=[0,\,\infty)$, for $x$, $y\in\mathbb{R}$ we have
\begin{align}
\begin{aligned}
\mathbb{P}_x\Big[h\rbra[\big]{X_{T_{B_n}}-y};&\,T_{B_n}<\infty\Big]+\varphi_{B_n}(x)\\
=&\hat{\mathbb{P}}_y\sbra[\Big]{\hat{h}\rbra[\big]{X_{T_{B_n}}-x},\,T_{B_n}<\infty}+\hat{\varphi}_{B_n}(y).
\end{aligned}
\end{align}
\end{enumerate}
\end{Prop}
The expressions of $\varphi_{B_n}$ and $\mu_{B_n}$ in $(i)$ were obtained in Section 4.1 of Iba--Rivero~\cite{Iba-Rivero} for the recurrent case. 
\begin{proof}
The invertibility of $\bfH_n^l$ (resp. $\bfH_n^u$) follows from the fact that $\bfH_n^l$ (resp. $\bfH_n^u$) is a lower (resp. upper) triangular $\rbra{n-1}\times\rbra{n-1}$ matrix with positive diagonal entries. To show $(i)$ and $(ii)$, it suffices to consider the case $\mathcal{H}=(-\infty,\,0]$; all the results in the case $\mathcal{H}=[0,\,\infty)$ follow by reflection. 

Assume $\mathcal{H}=(-\infty,\,0]$. To see $(i)$, note that $\mathbb{P}_x\sbra[\big]{h\rbra[\big]{X_{T_{B_n}}-M};\,T_{B_n}<\infty}=0$.  
Hence, by Eq.~\eqref{fundamental.identity} we have 
\begin{align}
\varphi_{B_n}(x)=h(x-M) ,
\end{align}
which implies $k(B_n)=0$ and $(i)$ by the uniqueness of $(\mu_{B_n},\,k(B_n))$. Similar expressions for $\hat{\varphi}_{B_n}(x)$ and $\hat{\mu}_{B_n}$ can be obtained by noting that $\hat{h}(x)=h(-x)$ and hence $\hat{k}_{B_n}=k_{B_n}$. To show $(ii)$, we have
\begin{align}
\begin{pmatrix}
h(x-b_1) - h(x-M)\\
h(x-b_2) - h(x-M)\\
\vdots \\
h(x-b_n) - h(x-M)
\end{pmatrix}
=
\left(
\begin{array}{c:ccc}
0 &  &  &  \\
\vdots &  & \hat{\bfH}_n^u  &  \\
0 &  &  & \\
\hdashline
0 & 0 & \ldots & 0
\end{array}
\right)
\begin{pmatrix}
\mathbb{P}_x\rbra[\big]{T_{B_n}=T_{b_1}<\infty}\\
\mathbb{P}_x\rbra[\big]{T_{B_n}=T_{b_2}<\infty}\\
\vdots\\
\mathbb{P}_x\rbra[\big]{T_{B_n}=T_{b_n}<\infty}
\end{pmatrix}
\end{align}
when $\mathcal{H}=(-\infty,\,0]$. 
Hence we obtain
\begin{align}
{\hat{\bfH}_n^u}\rbra[\Big]{\mathbb{P}_x\rbra[\big]{T_{B_n}=T_{b_{j+1}}<\infty}}_{j=1}^{n-1} = \rbra[\Big]{h(x-b_{j})-h(x-M)}_{j=1}^{n-1} .\label{calH<0.(ii)}
\end{align}
By the invertibility of $\hat{\bfH}_n^u=\bfH_n^l{}^\top$, we obtain $(ii)$. 
To see $(iii)$, note that by $(i)$ and $(ii)$ we have 
\begin{align}
&\,\,\mathbb{P}_x\sbra[\Big]{h\rbra[\big]{X_{T_{B_n}}-y};\,T_{B_n}<\infty} \notag\\
= &\,\,  
\begin{pmatrix}
h(b_2-y)\\
\vdots\\
h(b_n-y)
\end{pmatrix}^\top\rbra[\Big]{\mathbb{P}_x\rbra[\big]{T_{B_n}=T_{b_{j+1}}<\infty}}_{j=1}^{n-1}
+h(m-y)\mathbb{P}_x\rbra[\big]{T_{B_n}<\infty}\notag\\
&\,\,-h(m-y)\bfone_{n-1}{}^\top\rbra[\Big]{\mathbb{P}_x\rbra[\big]{T_{B_n}=T_{b_{j+1}}<\infty}}_{j=1}^{n-1} \notag\\
=&\,\,h(m-y)\rbra[\bigg]{1-\frac{\varphi_{B_n}(x)}{r_0(0)}}\notag\\
&\,\,+\rbra[\Big]{h(b_{j+1}-y)-h(m-y)}_{j=1}^{n-1}{}^\top {\hat{\bfH}_n^u}{}^{-1} \rbra[\Big]{h(x-b_j)-h(x-M)}_{j=1}^{n-1}\notag\\
=&\,\,h(m-y)-\frac{1}{r_0(0)}h(m-y)h(x-M)\notag\\
&\,\,+\rbra[\Big]{h(b_{j+1}-y)-h(m-y)}_{j=1}^{n-1}{}^\top {\hat{\bfH}_n^u}{}^{-1} \rbra[\Big]{h(x-b_j)-h(x-M)}_{j=1}^{n-1}\label{eq.3.01}
\end{align}
when $\mathcal{H}=(-\infty,\,0]$. 
When $\mathcal{H}=[0,\,\infty)$, note that $\hat{\mathcal{H}}=(-\infty,\,0]$. Also note that $\mathbb{P}_x\rbra[\big]{X_{T_{B_n}}=b_j;\,T_{B_n}<\infty}=\hat{\mathbb{P}}_{-x}\rbra[\big]{X_{T_{-B_n}}=-b_j;\,T_{B_n}<\infty}$ holds for  $j=1,\,\ldots,\,n$. Hence by considering Eq.~\eqref{eq.3.01} for the dual process and the set $\cbra[\big]{-b_n,\,-b_{n-1},\ldots,\,-b_1}$, we have 
\begin{align}
&\,\,\mathbb{P}_x\sbra[\Big]{h\rbra[\big]{X_{T_{B_n}}-y};\,T_{B_n}<\infty} \notag\\
=&\,\,h(M-y)-\frac{1}{r_0(0)}h(M-y)h(x-m)\notag\\
&\,\,+\rbra[\Big]{h(b_{j}-y)-h(M-y)}_{j=1}^{n-1}{}^\top{\hat{\bfH}_n^l}{}^{-1}\rbra[\Big]{h(x-b_{j+1})-h(x-m)}_{j=1}^{n-1}. \label{eq.3.02}
\end{align}
By observing the similar expression of $\hat{\mathbb{P}}_y\sbra[\big]{\hat{h}\rbra[\big]{X_{T_{B_n}}-x};\,T_{B_n}<\infty}$ and by noting that $\bfH_n^l{}^\top=\hat{\bfH}_n^u$ and $\bfH_n^u{}^\top=\hat{\bfH}_n^l$, we finally obtain $(iii)$.
\end{proof}

\subsection{In the case $\mathcal{H}=\cbra{0}$}
In the case $\mathcal{H}=\cbra{0}$, the equilibrium measure $\mu_{B_n}$ and the hitting distribution of $B_n$ can be expressed in terms of $\bfH_n$. 
\begin{Prop}\label{finite.set.h.not.0}
Assume $\mathcal{H}=\cbra{0}$ and let $n\ge2$. The following assertions hold. 
\begin{enumerate}
\item
The matrix ${\bfH_n}$ is invertible and ${\bfone_n}{}^\top{\bfH_n}^{-1}{\bfone_n}\neq0$. 
\item
We have $\varphi_{B_n}(x)=k(B_n)\rbra[\big]{{\bfh_x^n}{}^\top{\bfH_n}^{-1}\bfone_n-1}$ for $x\in\mathbb{R}$ and $k(B_n)=\hat{k}(B_n)>0$. Moreover, 
\begin{align}
\hspace{-14pt}\begin{cases}
\bfmu_n=k(B_n){\bfH_n}^{-1}\bfone_n,\\
\bfP_x^n={\hat{\bfH}_n}^{-1}{\bfh_x^n}-\varphi_{B_n}(x){\hat{\bfH}_n}^{-1}{\bfone_n}.
\end{cases}
\end{align}
\item
If $X$ is recurrent, then $k(B_n)=\rbra[\big]{{\bfone_n}{}^\top{\bfH_n}^{-1}{\bfone_n}}^{-1}$. 
\item
If $X$ is transient, then ${\bfone_n}{}^\top{\bfH_n}^{-1}{\bfone_n}\neq{r_0(0)}^{-1}$. Moreover, $C(B_n)=\hat{C}(B_n)$ and 
\begin{align}
k(B_n)=\frac{r_0(0)}{r_0(0){\bfone_n}{}^\top{\bfH_n}^{-1}{\bfone_n}-1},\quad C\rbra{B_n}=\frac{{\bfone_n}{}^\top{\bfH_n}^{-1}{\bfone_n}}{r_0(0){\bfone_n}{}^\top{\bfH_n}^{-1}{\bfone_n}-1}.
\end{align}
\item
Let $c_n(x,\,y)\coloneqq {\bfh_x^n}{}^\top{\bfH_n}^{-1}{\hat{\bfh}_y^n}$. Then $c_n(z,\,z)>0$ for $z\notin B_n$. Moreover, for $x$, $y\in\mathbb{R}$, 
\begin{align}
c_n(x,\,y)=&\hat{c}_n(y,\,x)\notag\\
=&\,\, \mathbb{P}_x\sbra[\Big]{h(X_{T_{B_n}}-y);\,T_{B_n}<\infty}+\varphi_{B_n}(x)+\frac{1}{k\rbra[\big]{B_n}}\varphi_{B_n}(x)\hat{\varphi}_{B_n}(y). 
\end{align}
This implies that  
\begin{align}
\begin{aligned}
\mathbb{P}_x\Big[h\rbra[\big]{X_{T_{B_n}}-y};&\,T_{B_n}<\infty\Big]+\varphi_{B_n}(x)\\
=&\hat{\mathbb{P}}_y\sbra[\Big]{\hat{h}\rbra[\big]{X_{T_{B_n}}-x},\,T_{B_n}<\infty}+\hat{\varphi}_{B_n}(y). 
\end{aligned}\label{symmetric.=.when.h>0}
\end{align}
\item 
Let $\bm{M}_n\coloneqq c_n(b_{n+1},\,b_{n+1}) {\bfH_n}^{-1} - {\bfH_n}^{-1}\hat{\bfh}_{b_{n+1}}^n {\bfh_{b_{n+1}}^n}{}^\top {\bfH_n}^{-1}$. We have 
\begin{align}
&{\bfH_2}^{-1}=\begin{pmatrix}
0 & \frac{1}{h(b_2-b_1)}\\
\frac{1}{h(b_1-b_2)} & 0 
\end{pmatrix},
\quad \det\, \bfH_2=-h(b_1-b_2)h(b_2-b_1);\\
&\begin{aligned}
&{\bfH_{n+1}}^{-1} = \frac{1}{c_n(b_{n+1},\,b_{n+1})}\begin{pmatrix}
\bm{M}_n & {\bfH_n}^{-1}\hat{\bfh}_{b_{n+1}}^n \\
{\bfh_{b_{n+1}}^n}{}^\top {\bfH_n}{}^{-1} & -1
\end{pmatrix},\\
&\det\, \bfH_{n+1}=(-1)^{n}h(b_1-b_2)h(b_2-b_1)\prod_{k=2}^{n} c_k\rbra{b_{k+1},\,b_{k+1}}.
\end{aligned}
\end{align}
\end{enumerate}
\end{Prop} 
The expressions of $\mu_{B_n}$ in $(ii)$ and $k(B_n)$ in $(iii)$ were obtained in Section 4.1 of Iba--Rivero~\cite{Iba-Rivero} for the recurrent case.

We need the following Lemma to prove Proposition~\ref{finite.set.h.not.0}; this is known as the Schur complement formula. 
\begin{Lem}\label{Schur.complement.formula}
Let $A$, $B$, $C$, $D$ be $m\times m$, $m\times n$, $n\times m$, $n\times n$ matrices, respectively. Let $M\coloneqq \rbra[\big]{\begin{smallmatrix}A&B\\C&D \end{smallmatrix}}$ be an $(m+n)\times (m+n)$ matrix. Assume that $A$ is invertible. Then $M$ is invertible iff $D-CA^{-1}B$ is invertible. Moreover, $\det M= \rbra{\det A}\rbra[\big]{\det\rbra[\big]{D-CA^{-1}B}}$, and, if $M^{-1}$ exists, then
\begin{align}
M^{-1}=
\begin{pmatrix}
A^{-1}+A^{-1}B\rbra{D-CA^{-1}B}^{-1}CA^{-1} & -A^{-1}B\rbra{D-CA^{-1}B}^{-1} \\
-\rbra{D-CA^{-1}B}^{-1}CA^{-1} & \rbra{D-CA^{-1}B}^{-1}
\end{pmatrix}
\end{align}
\end{Lem}
\begin{proof}
Let $I_r$ and $0_{r\times s}$ denote the $r\times r$ identity matrix and the $r\times s$ zero matrix for $r$, $s\in\mathbb{N}$. Note that 
\begin{align}
\begin{pmatrix}
I_m & 0_{m\times n} \\
-CA^{-1} & I_n
\end{pmatrix}
\begin{pmatrix}
A&B\\
C&D 
\end{pmatrix}
\begin{pmatrix}
I_m & -A^{-1}B \\
0_{n\times m} & I_n
\end{pmatrix}
= 
\begin{pmatrix}
A & 0_{m\times n} \\
0_{n\times m} & D-CA^{-1}B
\end{pmatrix}.
\end{align}
Hence the invertibility of $M$ is equivalent to that of $D-CA^{-1}B$. Moreover, if $M^{-1}$ exists, then
\begin{align}
M^{-1}=
\begin{pmatrix}
I_m & -A^{-1}B \\
0_{n\times m} & I_n
\end{pmatrix}
\begin{pmatrix}
A^{-1} & 0_{m\times n} \\
0_{n\times m} & \rbra[\big]{D-CA^{-1}B}^{-1}
\end{pmatrix}
\begin{pmatrix}
I_m & 0_{m\times n} \\
-CA^{-1} & I_n
\end{pmatrix},
\end{align}
which implies the desired expression for $M^{-1}$. 
\end{proof}
We now prove Proposition~\ref{finite.set.h.not.0}. Recall that, for any nonempty compact set $B$, $\mu_B(B)=1$ holds in the recurrent case, and, $\mu_B=r_0(0)m_B^0$ and $k(B)=r_0(0)\mu_B(B)-r_0(0)=r_0(0)^2C(B)-r_0(0)$ hold in the transient case, where $m_B^0$ is the $0$-capacity measure of $B$ and $C(B)=m_B^0(B)$. 
\begin{proof}[Proof of Proposition~\ref{finite.set.h.not.0}]
We first assume that $H_n{}^{-1}$ exists and prove $(ii)$ to $(v)$. 
Let us consider $(ii)$, $(iii)$ and $(iv)$. The expressions in $(ii)$ follow from~\eqref{H_n.phi_B_n} and the invertibility of $\bfH_n$. In the recurrent case, since $\mu_B(B)=1$ holds for every nonempty compact set $B$, we see 
\begin{align}
1={\bfone_n}{}^\top\bfmu_n=k(B_n){\bfone_n}{}^\top{\bfH_n}{}^{-1}{\bfone_n}.
\end{align} 
Since $\bfH_n{}^\top=\hat{\bfH}_n$, we have
\begin{align}
k(B_n)=\hat{k}(B_n)=\rbra[\big]{{\bfone_n}{}^\top{\bfH_n}{}^{-1}{\bfone_n}}^{-1},
\end{align} 
which proves $(iii)$ and ${\bfone_n}{}^\top{\bfH_n}{}^{-1}{\bfone_n}\neq0$. In the transient case, note that $k(B)=r_0(0)^2C(B)-r_0(0)$ and $\mu_B=r_0(0)m_B^0$ hold. Then by $\mu_n=k(B_n){\bfH_n}^{-1}\bfone_n$ and $C(B_n)=m_B^0(B_n)$, we see that 
\begin{align}
&\,\,C(B_n)=\frac{1}{r_0(0)}{\bfone_n}{}^\top\bfmu_n=\rbra[\big]{r_0(0)C(B_n)-1}{\bfone_n}{}^\top{\bfH_n}{}^{-1}{\bfone_n},
\end{align}
and consequently, 
\begin{align}
C(B_n)\rbra[\Big]{r_0(0)\rbra[\big]{{\bfone_n}{}^\top{\bfH_n}{}^{-1}{\bfone_n}}-1}={\bfone_n}{}^\top{\bfH_n}{}^{-1}{\bfone_n}.
\end{align}
This implies that ${\bfone_n}{}^\top{\bfH_n}{}^{-1}{\bfone_n}\neq r_0(0)^{-1}$ and $C(B_n)\neq r_0(0)^{-1}$. We also have 
\begin{align}
C(B_n)&
=\frac{{\bfone_n}{}^\top{\bfH_n}{}^{-1}{\bfone_n}}{\rbra[\big]{r_0(0)\rbra[\big]{{\bfone_n}{}^\top{\bfH_n}{}^{-1}{\bfone_n}}-1}},\\ 
k(B_n)&=r_0(0)^2C(B_n) - r_0(0)=\frac{r_0(0)}{\rbra[\big]{r_0(0)\rbra[\big]{{\bfone_n}{}^\top{\bfH_n}{}^{-1}{\bfone_n}}-1}}. 
\end{align} 
By $\bfH_n{}^\top=\hat{\bfH}_n$, we have $\hat{C}(B_n)=C(B_n)$ and $\hat{k}(B_n)=k(B_n)\neq0$. Hence we obtain $(iv)$. On the other hand, by noting that
\begin{align}
C(B_n)=0\quad\Longrightarrow \quad\bm{0}_n=\bfmu_n=k(B_n){\bfH_n}{}^{-1}\bfone_n\quad\Longrightarrow \quad\bm{0}_n=\bfone_n,
\end{align} 
we have $C(B_n)\neq 0$, which implies that ${\bfone_n}{}^\top{\bfH_n}{}^{-1}{\bfone_n}\neq 0$. Thus, combining the results from both the recurrent and transient cases, we obtain that ${\bfone_n}{}^\top{\bfH_n}{}^{-1}{\bfone_n}\neq0$ and $k(B_n)=\hat{k}(B_n)\neq0$ hold in both cases. By $\varphi_{B_n}(b_1)=0$, we have $k(B_n)=\int h(b_1-y)\mu_{B_n}(\cd y)\ge0$ and then $k(B_n)>0$. Hence ${\bfone_n}{}^\top{\bfH_n}{}^{-1}{\bfone_n}\neq0$ and $(ii)$ hold. 

Next, we compute $c_n(x,\,y)={\bfh_{x}^n}{}^\top{\bfH_n}{}^{-1}\hat{\bfh}_{y}^n$ which is defined in $(v)$. Note that, 
by $\bfH_n{}^\top=\hat{\bfH}_n$, we have $\hat{c}_n(y,\,x)={\hat{\bfh}_{y}^n}{}^\top{\hat{\bfH}_n}{}^{-1}\bfh_{x}^n=c_n(x,\,y)$. Also note that we have 
\begin{align}
{\bfh_{x}^n}{}^\top{\bfH_n}{}^{-1}={\bfP_x^n}{}^\top+\frac{\varphi_{B_n}(x)}{k(B_n)}{\hat{\bfmu}_n}{}^\top. 
\end{align}
by $(ii)$. Then 
\begin{align}
c_n(x,\,y) =&\,\,\rbra[\Big]{{\bfP_x^n}{}^\top+\frac{\varphi_{B_n}(x)}{k(B_n)}{\hat{\bfmu}_n}{}^\top}\hat{\bfh}_{y}^n\notag\\
=&\,\,\sum_{j=1}^n \mathbb{P}_x\rbra[\big]{T_{B_n}=T_{b_j}<\infty}h(b_j-y) +\frac{\varphi_{B_n}(x)}{k(B_n)} \sum_{j=1}^n \hat{\mu}_{B_n}\rbra[\big]{\cbra{b_j}}\hat{h}(y-b_j)\notag\\
=&\,\,\mathbb{P}_x\sbra[\Big]{h\rbra[\big]{X_{T_{B_n}}-y};\,T_{B_n}<\infty} + \frac{\varphi_{B_n}(x)}{k(B_n)}\rbra[\big]{\hat{\varphi}_{B_n}(y) + k(B_n)}.
\end{align}
Hence, the expression of $c_n(x,\,y)$ in $(v)$ holds and 
\begin{align}
c_n(x,\,y) 
=\,\,\hat{\mathbb{P}}_y\sbra[\Big]{\hat{h}\rbra[\big]{X_{T_{B_n}}-x};\,T_{B_n}<\infty} + \frac{\hat{\varphi}_{B_n}(y)}{k(B_n)}\rbra[\big]{\varphi_{B_n}(x) + k(B_n)}.
\end{align}
This implies Eq.~\eqref{symmetric.=.when.h>0}. Moreover, since $h$ is continuous, the assumption $\mathcal{H}=\cbra{0}$ implies that $\mathbb{P}_z\sbra[\big]{h\rbra[\big]{X_{T_{B_n}}-z};\,T_{B_n}<\infty}>0$ for $z\notin B_n$ when $\mathbb{P}_z\rbra{T_{B_n}<\infty}>0$. When $\mathbb{P}_z\rbra{T_{B_n}<\infty}=0$, we have $\varphi_{B_n}(z)=h(z-b_1)>0$ for $z\notin B_n$ by Eq.~\eqref{fundamental.identity}. Hence $c_n(z,\,z)>0$ for $z\notin B_n$. 
Thus we obtain $(iv)$. 

Now let us prove the invertibility of $\bfH_n$ and $(vi)$ by induction. Note that the existence of $\bfH_2$ is obvious. Suppose that $\bfH_n{}^{-1}$ exists for some $n\in\mathbb{N}$. Indeed, the invertibility of $\bfH_{n+1}$ follows from the existence of $\bfH_n{}^{-1}$. To see that, note that the matrix $\bfH_{n+1}$ can be expressed as follows: 
\begin{align}
\bfH_{n+1}=\begin{pmatrix}
0 & h(b_1-b_2) & \cdots & h(b_1-b_{n+1})\\
h(b_2-b_1) & 0 & \cdots & h(b_2-b_{n+1})\\
\vdots & \vdots & \ddots & \vdots\\
h(b_{n+1}-b_1) & h(b_{n+1}-b_2) & \cdots & 0 
\end{pmatrix}
=
\begin{pmatrix}
\bfH_n & \hat{\bfh}_{b_{n+1}}^n \\
{\bfh_{b_{n+1}}^n}{}^\top & 0
\end{pmatrix}.
\end{align}
By $b_{n+1}\notin B_n$ and $(v)$, we have $0-{\bfh_{b_{n+1}}^n}{}^\top{\bfH_n}{}^{-1}\hat{\bfh}_{b_{n+1}}^n =-c_n(b_{n+1},\,b_{n+1}) < 0 $. Then by Lemma~\ref{Schur.complement.formula}, we obtain the existence and the expression of ${\bfH_{n+1}}{}^{-1}$ in $(vi)$. To show $(vi)$, note that by the proof of Lemma~\ref{Schur.complement.formula}, we have 
\begin{align}
\begin{pmatrix}
I_n & 0_{n\times 1} \\
-{\bfh_{b_{n+1}}^n}{}^\top{\bfH_{n}}{}^{-1} & 1
\end{pmatrix}
{\bfH_{n+1}}
\begin{pmatrix}
I_n & -{\bfH_{n}}{}^{-1}\hat{\bfh}_{b_{n+1}}^n \\
0_{1\times n} & 1
\end{pmatrix}
= 
\begin{pmatrix}
{\bfH_{n}} & 0_{n\times 1} \\
0_{1\times n} & -c_n(b_{n+1},\,b_{n+1})
\end{pmatrix}.
\end{align}
Hence we have $\det \bfH_{n+1} =-c_n(b_{n+1},\,b_{n+1})\det \bfH_{n}$. Thus we obtain the expression in $(vi)$ by induction. 
\end{proof}

\section{Several properties of $\mu_B$ when $B$ is a general compact set}\label{general.set.case}
In this section, we always assume that~\ref{ass.A} holds. 
Since the matrix $\bfH_n$ in~\eqref{definition.of.matrix} depends only on $\cbra[\big]{b_i-b_j:\,i,\,j=1,\,\ldots,\,n}$ and the renormalized zero resolvent $h$, we see that the vector $\bfmu_n$ is invariant under translation of the set. Moreover, the equilibrium measure $\mu_B$ of a nonempty compact set $B$ has the following properties, noting that $B$ has a countable subset which is dense in $B$. 
\begin{Prop}\label{propeties.of.mu_B}
Let $B\subset\mathbb{R}$ be a nonempty compact set. Then 
\begin{enumerate}
\item
For $\beta\in\mathbb{R}$ and $x\in\mathbb{R}$, the following hold:
\begin{align}
&\varphi_{B+\beta}(x+\beta)=\varphi_{B}(x),\quad\mu_{B+\beta}(\cd y +\beta)=\mu_B(\cd y),\quad k(B+\beta)=k(B),\notag\\
&\mathbb{P}_{x+\beta}\sbra[\big]{X_{T_{B+\beta}}\in\cd y+\beta;\,T_{B+\beta}<\infty}=\mathbb{P}_{x}\sbra[\big]{X_{T_B}\in\cd y;\,T_B<\infty}, 
\end{align}
and $C(B+\beta)=C(B)$ in the transient case. 
\item
We have $k(B)=\hat{k}(B)$. Moreover, for $x$, $y\in\mathbb{R}$, it holds that
\begin{align}
\mathbb{P}_x\sbra[\big]{h\rbra[\big]{X_{T_{B}}-y};\,T_{B}<\infty}+\varphi_{B}(x)=\hat{\mathbb{P}}_y\sbra[\Big]{\hat{h}\rbra[\big]{X_{T_{B}}-x},\,T_{B}<\infty}+\hat{\varphi}_{B}(y).
\end{align}
\item
Assume that $X$ is recurrent. Assume, in addition, that there exist $\alpha\in\mathbb{R}$ and $r>0$ with $r\neq1$ such that for every $x\in\mathbb{R}$, $h(rx)=r^{\alpha-1}h(x)$. Then for $x\in\mathbb{R}$, the following hold: 
\begin{align}
&\varphi_{rB}(rx)=r^{\alpha-1}\varphi_{B}(x),\quad\mu_{rB}(r\cdot\cd y)=\mu_B(\cd y),\quad k(rB)=r^{\alpha-1}k(B),\notag\\
&\mathbb{P}_{rx}\sbra[\big]{X_{T_{rB}}\in r\cdot\cd y;\,T_{rB}<\infty}=\mathbb{P}_{x}\sbra[\big]{X_{T_B}\in\cd y;\,T_B<\infty}.
\end{align}
\end{enumerate}
\end{Prop}
\begin{proof}
Firstly, consider the case where $B$ is a finite set. For $B=\cbra[\big]{b}$, the results follow from $\varphi_B(x)=h(x-b)$, $\mu_B=\delta_b$, $k(B)=0$, $\mathbb{P}_x\rbra[\big]{T_B<\infty}=1-r_0(0)^{-1}h(x-b)$ and $\mathbb{P}_x\rbra[\big]{X_{T_B}\in \cdot;\,T_B<\infty}=\mathbb{P}_x\rbra[\big]{T_B<\infty}\delta_b$. Let $n\ge2$ and $B=B_n=\cbra{b_1,\,\ldots,\,b_n}$. $(ii)$ is a summary of $(v)$ of Proposition~\ref{finite.set.h.not.0} and $(iii)$ of~\ref{finite.set.h.has.0}. Let $\beta\in\mathbb{R}$ and $B_n'=B+\beta$. Then the matrix $\bfH_n$ and the vector $\bfh_x^n$ for $B$ and $B'$ satisfy $\bfH_n(B_n)=\bfH_n(B_n')$ and $\bfh_{x}^n(B_n)=\bfh_{x+\beta}^n(B_n')$, where $\bfH_n$ and $\bfh_x^n$ are defined in~\eqref{definition.of.matrix}. Hence, by Proposition~\ref{finite.set.h.not.0} and~\ref{finite.set.h.has.0}, the equations in $(i)$ hold. To prove $(iii)$, note that, under the assumption, we have $\bfH_n(rB_n)=r^{\alpha-1}\bfH_n(B_n)$ and $\bfh_{rx}^n(rB_n)=r^{\alpha-1}\bfh_{x}^n(B_n)$. Hence, again by Proposition~\ref{finite.set.h.not.0} and~\ref{finite.set.h.has.0}, the equations in $(iii)$ hold. 

Next, consider the general case where $B$ is a nonempty compact set. Let $B_n$, $n\in\mathbb{N}$ be increasing nonempty finite sets with $B=\overline{\bigcup_nB_n}$. Then the increasing sequences $\cbra{B_n+\beta}_{n\in\mathbb{N}}$ and $\cbra{rB_n}_{n\in\mathbb{N}}$ satisfy $B+\beta=\overline{\bigcup_n\rbra[\big]{B_n+\beta}}$ and $rB=\overline{\bigcup_nrB_n}$, respectively. Thus, by Theorem~\ref{convergence.of.mu_B}, we have
\begin{align}
&\varphi_{B+\beta}(x+\beta)=\lim_{n\rightarrow\infty}\varphi_{B_n+\beta}(x+\beta)=\lim_{n\rightarrow\infty}\varphi_{B_n}(x)=\varphi_{B}(x),\label{5.4}\\
&\mu_{B+\beta}(\cd y +\beta)=\text{w-}\lim_{n\rightarrow\infty}\mu_{B_n+\beta}(\cd y+\beta)=\text{w-}\lim_{n\rightarrow\infty}\mu_{B_n}(\cd y)=\mu_{B}(\cd y),\\
&k(B+\beta)=\lim_{n\rightarrow\infty}k(B_n+\beta)=\lim_{n\rightarrow\infty}k(B_n)=k(B), \label{5.6}
\end{align}
and
\begin{align}
&\,\,\mathbb{P}_{x+\beta}\sbra[\big]{X_{T_{B+\beta}}\in\cd y+\beta;\,T_{B+\beta}<\infty}\notag\\
=&\,\,\text{w-}\lim_{n\rightarrow\infty}\mathbb{P}_{x+\beta}\sbra[\big]{X_{T_{B_n+\beta}}\in\cd y+\beta;\,T_{B_n+\beta}<\infty}\notag\\
=&\,\,\text{w-}\lim_{n\rightarrow\infty}\mathbb{P}_{x}\sbra[\big]{X_{T_{B_n}}\in\cd y;\,T_{B_n}<\infty}\notag\\
=&\,\,\mathbb{P}_{x}\sbra[\big]{X_{T_B}\in\cd y;\,T_B<\infty}.\label{5.7}
\end{align}
Hence $(i)$ holds. The proof of $(iii)$ is similar. $(ii)$ follows from the last equality of Eq.~\eqref{5.4} and Eq.~\eqref{5.6} and Eq.~\eqref{5.7} and the corresponding equalities for the dual process.
\end{proof}
We also have the following relations between $\mu_B$ and $\mu_D$ where $B\subset D$. 
\begin{Prop}\label{mu_B.mu_D}
Let $B$ and $D$ be nonempty compact sets with $B\subset D$. Then
\begin{enumerate}
\item
We have $k(B)\le k(D)$ and $\varphi_B(x)\ge \varphi_D(x)$ for $x\in\mathbb{R}$. 
\item
It holds that
\begin{align}
\mu_B(\cd y)=&\,\,\int \hat{\mathbb{P}}_z\rbra[\big]{X_{T_B}\in \cd y,\,T_B<\infty}\mu_D(\cd z)\notag\\
=&\,\, 1_B(y)\cdot\mu_D(\cd y) + \int_{D\backslash B} \hat{\mathbb{P}}_z\rbra[\big]{X_{T_B}\in \cd y,\,T_B<\infty}\mu_D(\cd z).
\end{align}
\end{enumerate}
\end{Prop}
\begin{proof}
Since $T_B\ge T_D$, we see that $\varphi_B^q(x)\ge\varphi_D^q(x)$ for $x\in\mathbb{R}$ and $q>0$. Hence $\varphi_B(x)\ge\varphi_D(x)$. Also, noting that $\varphi_D=0$ on $B$ (see Eq.~\eqref{phi_B(B)={0}}) and $k(B)=\hat{k}(B)$, we have 
\begin{align}
\int \hat{\varphi}_B(x)\mu_D(\cd x)
=&\,\int \rbra[\bigg]{\int h(y-x)\hat{\mu}_B(\cd y)}\mu_D(\cd x)-k(B)\mu_D(D)\notag\\
=&\,\int \varphi_D(y) \hat{\mu}_B(\cd y) + k(D)\hat{\mu}_B(B)-\hat{k}(B)\mu_D(D)\notag\\
=&\, \lim_{q\rightarrow0+}\rbra[\Big]{r_q(0)\rbra[\big]{\mu_D^q(D)-1}\hat{\mu}_B^q(B)-r_q(0)\rbra[\big]{\hat{\mu}_B^q(B)-1}\mu_D^q(D)}\notag\\
=&\, \lim_{q\rightarrow0+}\rbra[\Big]{r_q(0)\mu_D^q(D)-r_q(0)\hat{\mu}_B^q(B)}\notag\\
=&\,\,k(D)-k(B).\label{k(D)-k(B)}
\end{align}
Thus $k(D)\ge k(B)$. This proves $(i)$. 

To see $(ii)$, let $\mu$ be the measure defined by 
\begin{align}
\mu(\cd y)=&\int \hat{\mathbb{P}}_z\rbra[\big]{X_{T_B}\in \cd y,\,T_B<\infty}\mu_D(\cd z). 
\end{align}
We now prove that $\mu=\mu_B$ by computing $\int h(x-y)\mu(\cd y)$ for $x\in\mathbb{R}$. Note that, by $(ii)$ of Proposition~\ref{propeties.of.mu_B}, we have
\begin{align}
\int h(x-y)\mu(\cd y)=&\,\int \hat{\mathbb{P}}_z\sbra[\Big]{\hat{h}\rbra[\big]{X_{T_B}-x},\,T_B<\infty}\mu_D(\cd z)\notag\\
=&\,\int \rbra[\big]{ \mathbb{P}_x\sbra[\big]{h\rbra[\big]{X_{T_{B}}-z};\,T_{B}<\infty}+\varphi_{B}(x) - \hat{\varphi}_{B}(z) }\mu_D(\cd z)\notag\\
=&\,\,\mathbb{P}_x\sbra[\big]{\varphi_D\rbra[\big]{X_{T_{B}}};\,T_{B}<\infty}+k(D)\mathbb{P}_x\rbra[\big]{T_{B}<\infty}\notag\\
&\,\,+\varphi_{B}(x)\mu_D(D)-\int \hat{\varphi}_B(z)\mu_D(\cd z).
\end{align}
Also note that it holds that
\begin{align}
&\,\,k(D)\mathbb{P}_x\rbra[\big]{T_{B}<\infty}+\varphi_{B}(x)\mu_D(D)\notag\\
=&\,\lim_{q\rightarrow0+}\rbra[\Big]{r_q(0)\rbra[\big]{\mu_D^q(D)-1}\mathbb{P}_x\sbra[\big]{\ce^{-qT_B}}+r_q(0)\rbra[\big]{1-\mathbb{P}_x\sbra[\big]{\ce^{-qT_B}}}\mu_D^q(D)}\notag\\
=&\,\lim_{q\rightarrow0+}\rbra[\Big]{r_q(0)\mu_D^q(D)-r_q(0)\mathbb{P}_x\sbra[\big]{\ce^{-qT_B}}}\notag\\
=&\,\,k(D)+\varphi_B(x)\label{k(D)+phi_B(x)}
\end{align}
Since we have $\int \hat{\varphi}_B(z)\mu_D(\cd z)=k(D)-k(B)$ by Eq.~\eqref{k(D)-k(B)}, it holds that 
\begin{align}
\int h(x-y)\mu(\cd y)=k(D)+\varphi_B(x) - \rbra[\big]{k(D)-k(B)}=\varphi_B(x) +k(B).
\end{align}
Thus, by the uniqueness of $(k(B),\,\mu_B)$, we obtain $\mu=\mu_B$. This proves the first equality in $(ii)$. To prove the second equality, note that by $(iii)$ of Proposition~\ref{Prop.of.hitting.time}, for any $C\subset \mathbb{R}$ and $z\in B$ we have 
\begin{align}
 \hat{\mathbb{P}}_z\rbra[\big]{X_{T_B}\in C,\,T_B<\infty}= \hat{\mathbb{P}}_z\rbra[\big]{X_{T_B}\in C,\,T_B<\infty,\,T_B\le T_z=0}=1_C(z).
\end{align}
Hence
\begin{align}
\mu_B(C)=&\int \hat{\mathbb{P}}_z\rbra[\big]{X_{T_B}\in C,\,T_B<\infty}\mu_D(\cd z)\notag\\
=&\int_B \hat{\mathbb{P}}_z\rbra[\big]{X_{T_B}\in C}\mu_D(\cd z)+\int_{D\backslash B} \hat{\mathbb{P}}_z\rbra[\big]{X_{T_B}\in C,\,T_B<\infty}\mu_D(\cd z)\notag\\
=&\int_B 1_C(z)\mu_D(\cd z)+\int_{D\backslash B} \hat{\mathbb{P}}_z\rbra[\big]{X_{T_B}\in C,\,T_B<\infty}\mu_D(\cd z).
\end{align}
This proves the second equality in $(ii)$.
\end{proof}
For the $q$-capacity $(q>0)$ measures between two $F_\sigma$ sets, similar results to the first equality in $(ii)$ can be found in~\cite[Proposition 42.5]{Sato}.

\section{The Green function $g_B(x,\,y)$ and Dynkin's formula}\label{Green.function}
For a nonempty $F_\sigma$ set $B$, let $R_q^B$, $q\ge0$, denote the $q$-resolvent operator for the process killed when hitting the set $B$: for $f\ge0$ and $x\in\mathbb{R}$,
\begin{align}
R_q^Bf(x)\coloneqq\mathbb{P}_x\sbra[\bigg]{\int_0^{T_B}\ce^{-qt}f(X_t)\cd t}.
\end{align}
By the strong Markov property, we have $R_qf=R_q^Bf+\mathbb{P}_{\cdot}\sbra[\big]{\ce^{-qT_B}R_qf\rbra[\big]{X_{T_B}}}$ for $q>0$. Hence, if the $q$-resolvent density $r_q$ exists for $q>0$, then for each $x\in\mathbb{R}$, the $q$-potential measure $C\mapsto R_q^B(x,\,C)\coloneqq R_q^B1_C(x)$ has a density and will be denoted by $g_B^q(x,\,y)$, $y\in\mathbb{R}$. The density $g_B^q$ is called the $q$-Green function of $B^c$. Moreover, if $r_q$ is finite, we have 
\begin{align}
g_B^q(x,\,y) = r_q(y-x)-\mathbb{P}_{x}\sbra[\big]{\ce^{-qT_B}r_q\rbra[\big]{y-X_{T_B}}},\quad x,\,y\in\mathbb{R},\,q>0. \label{g_B^q}
\end{align}
The existence of the $q$-resolvent density implies (ACP) given in~\cite[Definition 41.11]{Sato} (i.e. absolute continuity of $q$-potential measure for all $q\ge0$) by~\cite[Remark 41.12]{Sato}. If $r_q$ is a bounded and continuous function, then by~\cite[Eq.\,(41.12)]{Sato} it coincides with the unique $q$-co-excessive version given in~\cite[Theorem 41.16]{Sato}. Write $\hat{r}_q(x)=r_q(-x)$ for the resolvent density of the dual process, and let $\hat{g}_B^q$ denote its $q$-Green function, defined analogously to Eq.~\eqref{g_B^q}. Hence, under this condition, it follows from Hunt's switching formula~\cite[Corollary 42.4]{Sato} that 
\begin{align}
g_B^q(x,\,y)=&\,\,\hat{g}_B^q(y,\,x) \quad \text{$x$, $y\in\mathbb{R}$, $q>0$}.\label{Hunt.switching}
\end{align}
Assume that~\ref{ass.A} holds. Since $r_q$ is a bounded and continuous function for each $q>0$ (see Proposition~\ref{Prop.r_q}), the function $g_B^q(x,\,\cdot)$ is continuous for each $x\in\mathbb{R}$. 
By $(iii)$ and $(iv)$ of Proposition~\ref{Prop.of.hitting.time}, we have $g_B^q(x,\,y)=0$ if $x\in \overline{B}$. By Eq.~\eqref{Hunt.switching}, we also have $g_B^q(x,\,y)=\hat{g}_B^q(y,\,x)=0$ if $y\in \overline{B}$. By the definition of $R_q^B$, the function  $g_B^q(x,\,y)$ is non-decreasing as $q\downarrow0$ for $x$, $y\in\mathbb{R}$. 
Thus, the Green function for $B^c$, which is defined by $\lim_{q\rightarrow0+}g_B^q$, exists and satisfies
\begin{align}
\int g_B(x,\,y)f(y)\cd y=\mathbb{P}_x\sbra[\bigg]{\int_0^{T_B}f(X_t)\cd t},
\end{align}
where $x\in\mathbb{R}$ and $f\ge0$. In particular, we have the following result: 

\begin{Prop}\label{expression.of.g_B}
Assume that~\ref{ass.A} holds. Let $B\subset\mathbb{R}$ be nonempty and compact. Then $g_B(x,\,y)$, $x$, $y\in\mathbb{R}$ has the following properties: 
\begin{enumerate}
\item 
The function $g_B(x,\,y)$ is finite and
\begin{align}
g_B(x,\,y)=\varphi_B(x)-h(x-y)+\mathbb{P}_x\sbra[\big]{h(X_{T_B}-y);\,T_B<\infty}, \quad x,\,y\in\mathbb{R}.
\end{align} 
\item
The function $g_B$ is continuous on $\mathbb{R}\times\mathbb{R}$ and satisfies $g_B(x,\,y)=0$ whenever $x\in B$ or $y\in B$. 
\end{enumerate}
\end{Prop}
\begin{proof}
Note that the function $\varphi_B^q$ converges to $\varphi_B$ pointwise and $h_q$ converges to $h$ uniformly on compacts as $q\rightarrow0+$. Hence, for $x$, $y\in\mathbb{R}$, we have
\begin{align}
g_B^q(x,\,y) =&\,\, r_q(y-x)-\mathbb{P}_{x}\sbra[\big]{\ce^{-qT_B}r_q\rbra[\big]{y-X_{T_B}}}\notag\\
=&\, -h_q(x-y) + \mathbb{P}_{x}\sbra[\Big]{\ce^{-qT_B}h_q\rbra[\big]{X_{T_B}-y}} + \varphi_B^q(x)\notag\\
\rightarrow&\,\, \varphi_B(x)-h(x-y)+\mathbb{P}_x\sbra[\big]{h(X_{T_B}-y);\,T_B<\infty}\quad\text{as $q\rightarrow0+$}.
\end{align}
Since $g_B=\lim_{q\rightarrow0+}g_B^q$, we obtain $(i)$. 
Since $g_B^q(x,\,y)=0$ if $x\in B$ or $y\in B$  for $q>0$, we obtain the same property of $g_B$. The continuity of $g_B(x,\,y)$ in $x$ follows from $(ii)$ of Proposition~\ref{propeties.of.mu_B}. By subadditivity we have 
\begin{align}
\abs{g_B(x,\,y+t)-g_B(x,\,y)}\le 2\rbra{h(-t)+h(t)}.
\end{align}
Hence the joint continuity of $g_B$ holds. 
\end{proof}
Here are some useful properties of the function $g_B$.
\begin{Prop}\label{Prop.g_B}
Assume that~\ref{ass.A} holds. Let $B\subset\mathbb{R}$ be nonempty and compact. Then 
\begin{enumerate}
\item
For any compact subset $C\subset\mathbb{R}$, it holds that 
\begin{align}
\sup_{x\in C,\,\,y\in\mathbb{R}}
g_B(x,\,y)<\infty.
\end{align}
\item
For $x\in\mathbb{R}$ and any compact set $D$ with $B\subset D$, it holds that
\begin{align}
\int g_B(x,\,y)\mu_D(\cd y)=\varphi_B(x)-\varphi_D(x).
\end{align}
\item
In the recurrent case, we have 
\begin{align}
\lim_{y\rightarrow\pm\infty}g_B(x,\,y)=\varphi_B(x)\pm\frac{1}{m^2}\mathbb{P}_x\sbra[\big]{x-X_{T_B}},
\end{align}
where $x\in\mathbb{R}$ and $m^2\coloneqq\mathbb{P}\sbra[\big]{{X_1}^2}\in (0,\,\infty]$.
\end{enumerate}
\end{Prop}
\begin{proof}
By Eq.~\eqref{Hunt.switching}, 
we have
\begin{align}
g_B(x,\,y)=&\,\,\hat{g}_B(y,\,x) \quad \text{$x$, $y\in\mathbb{R}$}.\label{symmetric.g_B}
\end{align}
Let $x$, $y\in\mathbb{R}$ and $z\in B$. We also have 
\begin{align}
g_B(x,\,y)=&\,\,\hat{g}_B(y,\,x)\notag\\
=&\,\,\hat{h}(y-z)-\hat{\mathbb{P}}_y\sbra[\Big]{\hat{h}(X_{T_B}-z);\,T_B<\infty}\notag\\
&\,\, - \hat{h}(y-x)+\hat{\mathbb{P}}_y\sbra[\Big]{\hat{h}(X_{T_B}-x);\,T_B<\infty}\notag\\
\le&\,\,\hat{h}(x-z) + \hat{h}(z-x).
\end{align}
The second equality follows from the expression of $\hat{\varphi}_B$. The inequality follows from subadditivity. Hence by the continuity of $h$, we obtain $(i)$. Let $x\in\mathbb{R}$ and let $D$ be a compact set with $B\subset D$. Then by the expression of $g_B(x,\,y)$ in Proposition~\ref{expression.of.g_B}, we have 
\begin{align}
\int g_B(x,\,y)\mu_D(\cd y)=&\,\,\varphi_B(x)\mu_D(D)-\int h(x-y)\mu_D(\cd y) \notag\\
 &\,\,+ \mathbb{P}_x\sbra[\bigg]{\int h(X_{T_B}-y)\mu_D(\cd y);\,T_B<\infty} \notag\\
=&\,\,\varphi_B(x)\mu_D(D)-\varphi_D(x)-k(D) \notag\\
&\,\,+\mathbb{P}_x\sbra[\big]{\varphi_D(X_{T_B});\,T_B<\infty}+k(D)\mathbb{P}_x\rbra[\big]{T_B<\infty}
\end{align}
By Eq.~\eqref{k(D)+phi_B(x)} we have $\varphi_B(x)\mu_D(D)+k(D)\mathbb{P}_x\rbra[\big]{T_B<\infty}=k(D)+\varphi_B(x)$. 
By the compactness of $B$ we see $X_{T_B}\in B$. Thus $\varphi_D(X_{T_B})=0$ on $\cbra{T_B<\infty}$ by~\eqref{phi_B(B)={0}}. 
Hence we obtain
\begin{align}
\int g_B(x,\,y)\mu_D(\cd y)=\varphi_B(x)-\varphi_D(x). 
\end{align}
This proves $(ii)$. To see $(iii)$, note that by $(iv)$ of Proposition~\ref{Prop.h}, we have 
\begin{align}
\lim_{y\rightarrow\pm\infty}\rbra[\big]{h(z+y)-h(y)}=\pm \frac{z}{m^2} 
\end{align}
for $z\in \mathbb{R}$. By subadditivity and continuity of $h$ we have 
\begin{align}
\abs[\big]{h\rbra[\big]{X_{T_B}-y}-h\rbra[\big]{x-y}}\le&\,\, h\rbra[\big]{X_{T_B}-x} + h\rbra[\big]{x-X_{T_B}} \notag\\
\le&\,\, \sup_{\omega\in B-x}\rbra{h(\omega) +h(-\omega)}<\infty. 
\end{align} 
In the recurrent case, $r_q(0)\rightarrow r_0(0)=\infty$ holds and hence $\mathbb{P}_x\rbra[\big]{T_B<\infty}=1-r_0(0)^{-1}\varphi_B(x)=1$. Thus, by the dominated convergence theorem, we obtain
\begin{align}
g_B(x,\,y)=\varphi(x) +\mathbb{P}_x\sbra[\big]{h\rbra[\big]{X_{T_B}-y}-h(x-y)}\rightarrow \varphi(x) \pm \frac{1}{m^2}\mathbb{P}_x\sbra[\big]{x-X_{T_B}}
\end{align}
as $y\rightarrow\pm\infty$. 
\end{proof}
For any Markov time $\tau$ and $x\in\mathbb{R}$ with $\mathbb{P}_x\sbra{\tau}<\infty$, Dynkin's formula (formula $(5.8)$ in~\cite{Dynkin})  states that for $f\in\mathcal{D}(\cA)$, the following equation holds:
\begin{align}
\mathbb{P}_x\sbra[\big]{f\rbra[\big]{X_\tau}}-f(x)=\mathbb{P}_x\sbra[\bigg]{\int_0^\tau \cA f(X_s)\cd s}. 
\end{align}
Let $B\subset\mathbb{R}$ be nonempty and compact. Note that by the monotone convergence theorem, we have 
\begin{align}
\frac{1}{q}\rbra[\big]{\mathbb{P}_x\rbra[\big]{T_B<\infty}-\mathbb{P}_x\sbra[\big]{\ce^{-qT_B}}}&=\mathbb{P}_x\sbra[\bijg]{T_B\int_0^1\ce^{-sqT_B}\cd s;\,T_B<\infty}\notag\\
&\nearrow\mathbb{P}_x\sbra[\big]{T_B;\,T_B<\infty}
\end{align}
as $q\rightarrow0+$. If~\ref{ass.A} holds and $X$ is recurrent, by $\mathbb{P}_x\rbra[\big]{T_B<\infty}=1-r_0(0)^{-1}\varphi_B(x)=1$ and $qr_q(0)\rightarrow0$ as $q\rightarrow0+$ (see Proposition~\ref{Prop.r_q}) we have 
\begin{align}
\mathbb{P}_x\sbra[\big]{T_B}=\lim_{q\rightarrow0+} \frac{1}{q}\rbra[\big]{1-\mathbb{P}_x\sbra[\big]{\ce^{-qT_B}}}=\lim_{q\rightarrow0+}\frac{\varphi_B^q(x)}{qr_q(0)}=\infty\quad\text{when $\varphi_B(x)>0$}.
\end{align}
The following Proposition shows that Dynkin's formula still holds for $T_B$ and suitable functions. Recall that $E=\cbra[\big]{f\in\mathcal{D}(\cA):\,f,\,\cA f\in L^1}$. We will use the following Proposition~\ref{Dynkin.formula} to prove Theorem~\ref{Thm.character.by.h}. 
\begin{Prop}\label{Dynkin.formula}
Assume that~\ref{ass.A} holds. Let $B\subset\mathbb{R}$ be nonempty and compact. Then for $f\in E$ and $x\in\mathbb{R}$, it holds that
\begin{align}
\mathbb{P}_x\sbra[\big]{f\rbra[\big]{X_{T_B}};\,T_B<\infty}-f(x)=\int g_B(x,\,y)\cA f(y)\cd y=\mathbb{P}_x\sbra[\bigg]{\int_0^{T_B}\cA f(X_t)\cd t}.
\end{align}
\end{Prop}
\begin{proof}
Let $f\in E$ and $x\in\mathbb{R}$. By Proposition~\ref{Prop.g_B} we have $g_B(x,\,\cdot)\cA f\in L^1$. Hence by the dominated convergence theorem we have
\begin{align}
\int g_B(x,\,y)\cA f(y)\cd y=&\lim_{q\rightarrow0+}\int \cA f(y) g_B^q(x,\,y)\cd y \notag\\
=& \lim_{q\rightarrow0+} \rbra[\big]{R_q\cA f(x) - \mathbb{P}_x\sbra[\big]{\ce^{-qT_B}R_q\cA f\rbra[\big]{X_{T_B}}}} \notag\\
=& -f(x) + \mathbb{P}_x\sbra[\big]{f\rbra[\big]{X_{T_B}};\,T_B<\infty}.
\end{align}
The last equality follows from the fact that $\norm[\big]{R_q \cA f+f}_\infty\rightarrow0$ as $q\rightarrow0+$, see $(iii)$ of Proposition~\ref{Prop.of.E}.
\end{proof}

\section{Proof of Theorem~\ref{Thm.main.density}}\label{Proof.of.density}
For the proof of Theorem~\ref{Thm.main.density}, we use the following theorem, which is called the Ikeda--Watanabe formula (see~\cite[Theorem 1]{Ikeda-Watanabe}). 
\begin{Prop}\label{Ikeda-Watanabe}
Assume that $B\subset\mathbb{R}$ is closed. Then for Borel subset $C\subset\mathring{B}$ and $x\in B^c$, we have
\begin{align}
\mathbb{P}_x\rbra[\big]{T_B<\infty,\,X_{T_B}\in C}=\mathbb{P}_x\sbra[\bigg]{\int_0^{T_B}\nu\rbra[\big]{C-X_t}\cd t}.
\end{align}
\end{Prop}

Now let us prove Theorem~\ref{Thm.main.density}. In this section,~\ref{ass.A} is assumed to hold. Our claim is that there exists a constant $\kappa\ge0$ such that for any compact set $B$ with $\mathring{B}\neq\emptyset$ and any $C\subset\mathring{B}$, it holds that 
\begin{align}
\mu_B(C)=\int_C\rbra[\bigg]{\kappa+\int \varphi_B(x+y)\nu(\cd y)}\cd x,
\end{align}
and $\kappa=0$ in the recurrent case. Let $B\subset\mathbb{R}$ be compact with $\mathring{B}\neq\emptyset$. Let $C\subset \mathring{B}$. Then by the Ikeda--Watanabe formula (see Proposition~\ref{Ikeda-Watanabe}) and Proposition~\ref{expression.of.g_B}, we have 
\begin{align}
\hat{\mathbb{P}}_y\rbra[\big]{X_{T_B}\in C,\,T_B<\infty}=\hat{\mathbb{P}}_y\rbra[\bigg]{\int_0^{T_B}\hat{\nu}\rbra[\big]{C-X_t}\cd t}=\int \hat{g}_B(y,\,x)\nu(x-C)\cd x,
\end{align}
where $y\in B^c$. Hence for any compact set $D$ with $B\subset D$, by Eq.~\eqref{symmetric.g_B}, Proposition~\ref{mu_B.mu_D} and Proposition~\ref{Prop.g_B}, we have
\begin{align}
\mu_B(C)=&\,\,\mu_D(C)+\int_{D\backslash B} \hat{\mathbb{P}}_y\rbra[\big]{X_{T_B}\in C,\,T_B<\infty}\mu_D(\cd y)\notag\\
=&\,\,\mu_D(C)+\int_{D\backslash B}\rbra[\bigg]{\int g_B(x,\,y)\nu(x-C)\cd x}\notag\\
=&\,\,\mu_D(C)+\int \rbra[\big]{\varphi_B(x)-\varphi_D(x)}\nu(x-C)\cd x.\label{mu_B.mu_D_n}
\end{align}
This equation holds for every compact set $D$ which satisfies $B\subset D$. Let $\cbra{D_n}_{n\in\mathbb{N}}$ be an increasing sequence of compact subsets of $\mathbb{R}$ which satisfies $B\subset D_1$ and $\mathbb{R}=\overline{\bigcup_n D_n}$. Note that the following holds for $n\in\mathbb{N}$: 
\begin{align}
\varphi_{D_n}(x)=h(x-z)-\mathbb{P}_x\sbra[\big]{h(X_{T_{D_n}}-z);\,T_{D_n}<\infty}\le h(x-z),\quad x\in\mathbb{R},\,\,z\in D_n.
\end{align}
Hence we obtain $\varphi_{D_n}(x)\le h(d(x,\,D_n)) + h(-d(x,\,D_n))\rightarrow 0$ as $n\rightarrow\infty$ for $x\in\mathbb{R}$. By Proposition~\ref{mu_B.mu_D} we see that $\cbra[\big]{\varphi_{D_n}(x)}_{n\in\mathbb{N}}$ is non-increasing for $x\in\mathbb{R}$. Hence we obtain that $\varphi_{D_n}(x)\searrow0$ as $n\rightarrow\infty$. Then by the monotone convergence theorem, we have 
\begin{align}
\int \rbra[\big]{\varphi_B(x)-\varphi_{D_n}(x)}\nu(x-C)\cd x\rightarrow \int \varphi_B(x)\nu(x-C)\cd x. \label{mu_B.mu_D_n.limit}
\end{align}
Recall that by Proposition~\ref{mu_B.mu_D}, we see that $\cbra[\big]{\mu_{D_n}(C)}_{n\in\mathbb{N}}$ is non-increasing. 
Moreover, we have the following result:
\begin{Lem}\label{existence.pi^B}
Let $B$, $D_n$ ($n\in\mathbb{N}$) be compact subsets of $\mathbb{R}$ such that $\mathring{B}\neq\emptyset$, $B\subset D_1$, $D_n$ is increasing in $n\in\mathbb{N}$ and $\mathbb{R}=\overline{\bigcup_nD_n}$. Then the set function defined as follows is a finite Borel measure:  
\begin{align}
C\mapsto\lim_{n\rightarrow\infty}\mu_{D_n}\rbra[\Big]{\mathring{B}\cap C}=\inf_n\mu_{D_n}\rbra[\Big]{\mathring{B}\cap C}\quad\text{for any Borel subset $C\subset\mathbb{R}$}.
\end{align}
This measure, denoted by $\pi^B$, does not depend on the choice of $\cbra{D_n}_{n\in\mathbb{N}}$, is concentrated on $\mathring{B}$ and satisfies the following: 
\begin{align}
\pi^B(C)=\mu_B\rbra[\Big]{\mathring{B}\cap C}-\int\varphi_B(x)\nu\rbra[\Big]{x-\mathring{B}\cap C} \cd x,
\end{align}
where $C$ is any Borel subset of $\mathbb{R}$. Moreover, $\pi^B\equiv0$ in the recurrent case.
\end{Lem}
\begin{proof}[Proof of Lemma~\ref{existence.pi^B}]
Let $\pi^{\cbra{D_n}}$: $C\mapsto\lim_{n\rightarrow\infty}\mu_{D_n}\rbra[\big]{\mathring{B}\cap C}$. By Proposition~\ref{mu_B.mu_D} we see that $\pi^{\cbra{D_n}}(C)=\inf_n\mu_{D_n}\rbra[\Big]{\mathring{B}\cap C}$. Hence $\pi^{\cbra{D_n}}$ is well-defined and is finite for $C\subset\mathbb{R}$. Let us show that $\pi^{\cbra{D_n}}$ is a finite measure. Note that $\pi^{\cbra{D_n}}(\emptyset)=\lim_{n\rightarrow\infty}\mu_{D_n}\rbra[\big]{\emptyset}=0$. Let $C_n\subset\mathbb{R}$, $n\in\mathbb{N}$, be disjoint. Then we have 
\begin{align}
\pi^{\cbra{D_n}}\rbra[\bigg]{\bigcup_{k=1}^{\infty}C_k}=&\lim_{n\rightarrow\infty}\mu_{D_n}\rbra[\bigg]{\bigcup_{k=1}^{\infty}\rbra[\Big]{\mathring{B}\cap C_k}}\notag\\
=&\lim_{n\rightarrow\infty}\sum_{k=1}^\infty\mu_{D_n}\rbra[\Big]{\mathring{B}\cap C_k}\notag\\
=&\sum_{k=1}^\infty\lim_{n\rightarrow\infty}\mu_{D_n}\rbra[\Big]{\mathring{B}\cap C_k}.
\end{align}
The last equality holds by the dominated convergence theorem, since $\mu_{D_n}\rbra[\big]{\mathring{B}\cap C_k}\le\mu_{D_1}\rbra[\big]{\mathring{B}\cap C_k}$ ($n$, $k\in\mathbb{N}$) holds by Proposition~\ref{mu_B.mu_D} and $\sum_{k=1}^\infty\mu_{D_1}\rbra[\big]{\mathring{B}\cap C_k}\le\mu_{D_1}\rbra{D_1}<\infty$. Thus we see $\pi^{\cbra{D_n}}$ is a finite measure by $\pi^{\cbra{D_n}}(\mathbb{R})\le\mu_{D_1}\rbra{D_1}<\infty$. We also have 
\begin{align}
\pi^{\cbra{D_n}}(C)=&\,\lim_{n\rightarrow\infty}\mu_{D_n}\rbra[\Big]{\mathring{B}\cap C}\notag\\
=&\,\,\mu_B\Big(\mathring{B}\cap C\Big)-\lim_{n\rightarrow\infty}\int \rbra[\big]{\varphi_B(x)-\varphi_{D_n}(x)}\nu\big(x-\mathring{B}\cap C\big)\cd x\notag\\
=&\,\,\mu_B\Big(\mathring{B}\cap C\Big)-\int \varphi_B(x)\nu\big(x-\mathring{B}\cap C\big)\cd x,\quad \text{$C\subset\mathbb{R}$} \label{pi^D_n}
\end{align}
by Eq.~\eqref{mu_B.mu_D_n} and Eq.~\eqref{mu_B.mu_D_n.limit}. Hence $\pi^{\cbra{D_n}}$ does not depend on $\cbra{D_n}_{n\in\mathbb{N}}$ since the right hand side of Eq.~\eqref{pi^D_n} does not depend on $\cbra{D_n}_{n\in\mathbb{N}}$. Let $\pi^B\coloneqq\pi^{\cbra{D_n}}$. By the definition of $\pi^{\cbra{D_n}}$, we see that $\pi^B\big(\mathring{B}^c\big)=0$. 
Next, assume that $X$ is recurrent and let us show that $\pi^B\big(\mathring{B}\big)=0$. Note that, in the recurrent case, $\mu_K$ is a probability measure for a nonempty compact set $K$. Let $r>0$ be such that $B\subset[-r,\,r]$. For $n\in\mathbb{N}$, let $K_n=[-(2n-1)r,\,(2n-1)r]$ and $B_n=B+(2n-2)r$. Then $B_n\subset K_n$ and $B_1=B$ and $\mathring{B}_n=\mathring{B}+(2n-2)r$. Moreover, the sets $\cbra[\big]{\mathring{B}_n}_{n\in\mathbb{N}}$ are disjoint and $\cbra{K_n}_{n\in\mathbb{N}}$ is an increasing sequence of compact sets which satisfies $\bigcup_nK_n=\mathbb{R}$. Note that, by $(i)$ of Proposition~\ref{propeties.of.mu_B}, we have 
\begin{align}
\pi^{B_n}\Big(\mathring{B}_n\big)=&\mu_{B+(2n-2)r}\Big(\mathring{B}+(2n-2)r\big)-\int \varphi_{B+(2n-2)r}(x)\nu\big(x-\mathring{B}-(2n-2)r\big)\cd x\notag\\
=&\mu_{B}\Big(\mathring{B}\Big)-\int \varphi_{B}(x-(2n-2)r)\nu\big(x-(2n-2)r-\mathring{B}\big)\cd x\notag\\
=&\pi^{B}\Big(\mathring{B}\Big) 
\end{align}
for $n\in\mathbb{N}$. Noting that $\pi^{B_k}\big(\mathring{B}_k\big)=\inf_{n\ge k}\mu_{K_n}\big(\mathring{B}_k\big)$ ($k\in\mathbb{N}$), we have 
\begin{align}
n\pi^B\Big(\mathring{B}\Big)=\sum_{k=1}^n \pi^{B_k}\Big(\mathring{B}_k\Big)\le\sum_{k=1}^n \mu_{K_n}\Big(\mathring{B}_k\Big) = \mu_{K_n}\rbra[\bigg]{\bigcup_{k=1}^n\mathring{B}_k}\le1,\quad\text{$n\in\mathbb{N}$}.
\end{align}
Thus $\pi^B\big(\mathring{B}\big)=0$. This completes the proof.
\end{proof}
Next, consider the structure of $\pi^B$. 
We have the following result. 
\begin{Lem}\label{structure.pi^B}
There exists a constant $\kappa\ge0$ such that, for a compact set $B$ with $\mathring{B}\neq\emptyset$, it holds that 
\begin{align}
\pi^B(\cd y)=\kappa 1_{\mathring{B}}(\cd y)\Leb(\cd y).
\end{align}
In particular, we have $\kappa=0$ in the recurrent case.
\end{Lem}
\begin{proof}
First, we show that for compact sets $B$ and $D$ with $\mathring{B}\neq\emptyset$ and $B\subset D$, it holds that 
\begin{align}
\pi^B=1_{\mathring{B}}\pi^D.
\end{align} 
Let $\cbra{D_n}_{n\in\mathbb{N}}$ be an increasing sequence of compact subsets of $\mathbb{R}$ which satisfies $D\subset D_1$ and $\mathbb{R}=\overline{\bigcup_nD_n}$. Then for $C\subset\mathbb{R}$, we have 
\begin{align}
\pi^B(C)=\lim_{n\rightarrow\infty}\mu_{D_n}\rbra[\Big]{\mathring{B}\cap C} = \lim_{n\rightarrow\infty}\mu_{D_n}\rbra[\Big]{D\cap\rbra[\big]{\mathring{B}\cap C}}=\pi^D\Big(\mathring{B}\cap C\Big). 
\end{align}
Thus $\pi^B=1_{\mathring{B}}\pi^D$. Next, let $\cbra{B_n}_{n\in\mathbb{N}}$ be an increasing sequence of compact subsets of $\mathbb{R}$ with $\bigcup_n\mathring{B}_n=\mathbb{R}$. Let 
\begin{align}
\text{$\pi_{\cbra{B_n}}$: $C\mapsto\lim_{n\rightarrow\infty}\pi^{B_n}(C)$}\label{definition.pi}
\end{align} 
be a set function on the Borel $\sigma$-field of $\mathbb{R}$. Let us show that $\pi_{\cbra{B_n}}$ is a locally finite measure. Let $C$ be a Borel subset of $\mathbb{R}$. Then $\pi_{\cbra{B_n}}(C)$ exists since 
\begin{align}
\pi^{B_n}(C)=\pi^{B_{n+1}}\Big(C\cap \mathring{B}_n\Big)\le\pi^{B_{n+1}}(C).
\end{align}
We also have $\pi_{\cbra{B_n}}(\emptyset)=\lim_{n\rightarrow\infty}\pi^{B_n}(\emptyset)=0$. Let $\cbra{C_n}_{n\in\mathbb{N}}$ be disjoint. Then by the monotone convergence theorem, we have 
\begin{align}
\pi_{\cbra{B_n}}\rbra[\bigg]{\bigcup_{k=1}^\infty C_k}=\lim_{n\rightarrow\infty}\pi^{B_n}\rbra[\bigg]{\bigcup_{k=1}^\infty C_k}=\lim_{n\rightarrow\infty}\sum_{k=1}^\infty \pi^{B_n}\rbra[\big]{C_k}=\sum_{k=1}^\infty\pi_{\cbra{B_n}}\rbra[\big]{C_k}. 
\end{align}
Hence $\pi_{\cbra{B_n}}$ is a measure. Let us prove that $\pi_{\cbra{B_n}}$ is locally finite. It is enough to show that $\pi_{\cbra{B_n}}(K)<\infty$ holds for any compact set $K$. By compactness, we can take $m\in\mathbb{N}$ with $K\subset \mathring{B}_m$. Then by $\pi^{B_m}=1_{\mathring{B}_m}\pi^{B_n}$ for $n\ge m$ and $\pi^{B_m}(\mathbb{R})<\infty$ (see Lemma~\ref{existence.pi^B}), we have
\begin{align}
\pi_{\cbra{B_n}}(K)=\lim_{n\rightarrow\infty}\pi^{B_n}\rbra[\Big]{\mathring{B}_m\cap K}=\pi^{B_m}\rbra[\big]{K}<\infty.\label{sigma.finite.pi}
\end{align}
Furthermore, we have that $\pi_{\cbra{B_n}}$ does not depend on the choice of $\cbra{B_n}_{n\in\mathbb{N}}$. Let us prove this. 
For $i=1$, $2$, let $\cbra[\big]{B_n^i}_{n\in\mathbb{N}}$ be increasing sequences of compact subsets of $\mathbb{R}$ which satisfies $\bigcup_n\mathring{B}_n^i=\mathbb{R}$. It is enough to show that $\pi_{\cbra{B_n^1}}(C)=\pi_{\cbra{B_n^2}}(C)$ holds for any compact set $C$. For $n\in\mathbb{N}$, set $B_n=B_n^1\cup B_n^2$. 
Then $B_n$ is increasing in $n$ and $\bigcup_n\mathring{B}_n=\mathbb{R}$. 
Note that $\pi^{B_n^1}=1_{\mathring{B}_n^1}\pi^{B_n}$ and $\pi^{B_n^2}=1_{\mathring{B}_n^2}\pi^{B_n}$ hold. Let $k\in\mathbb{N}$ satisfy $C\subset \mathring{B}_k^1\cap \mathring{B}_k^2$. Then we have the following equations and these show that $\pi_{\cbra{B_n^1}}(C)=\pi_{\cbra{B_n^2}}(C)$: 
\begin{align}
\pi_{\cbra{B_n^1}}(C)=\lim_{n\rightarrow\infty}\pi^{B_n^1}(C)=\lim_{n\rightarrow\infty}\pi^{B_n}\rbra[\Big]{C\cap\mathring{B}_n^1}=\lim_{n\rightarrow\infty}\pi^{B_n}(C)=\pi_{\cbra{B_n}}(C),\\
\pi_{\cbra{B_n^2}}(C)=\lim_{n\rightarrow\infty}\pi^{B_n^2}(C)=\lim_{n\rightarrow\infty}\pi^{B_n}\rbra[\Big]{C\cap\mathring{B}_n^2}=\lim_{n\rightarrow\infty}\pi^{B_n}(C)=\pi_{\cbra{B_n}}(C).
\end{align}
We may write $\pi$ for $\pi_{\cbra{B_n}}$ for some (and hence any) choice of $\cbra{B_n}$. 
We also have $\pi^B=1_{\mathring{B}}\pi$ for any compact set $B$ with $\mathring{B}\neq\emptyset$. It is enough to show that $\pi^B(C)=\pi\big(\mathring{B}\cap C\big)$ holds for $C\subset\mathbb{R}$. To prove this, let $B_1=B$ and $\cbra{B_n}_{n\in\mathbb{N}}$ be an increasing sequence of compact sets with $\bigcup_{n}\mathring{B}_n=\mathbb{R}$. Then by $B=B_1$, we have $\pi^B=1_{\mathring{B}}\pi^{B_n}$, $n\in\mathbb{N}$. Hence 
\begin{align}
\pi^B(C)=\pi^{B_n}\Big(\mathring{B}\cap C\Big)=\lim_{n\rightarrow\infty}\pi^{B_n}\Big(\mathring{B}\cap C\Big)=\pi\Big(\mathring{B}\cap C\Big).
\end{align}
Moreover, $\pi$ is invariant under shifts, that is, $\pi(\cd y+\delta)=\pi(\cd y)$ holds for any $\delta\in\mathbb{R}$. To see this, it is enough to show that $\pi(C+\delta)=\pi(C)$ holds for any compact set $C$ and $\delta\in\mathbb{R}$. The case $C=\emptyset$ is trivial. Let $\delta\in\mathbb{R}$ and $C\neq\emptyset$ be compact and $B$ be another compact set with $C\subset\mathring{B}$. Then we have $\pi^B=1_{\mathring{B}}\pi$ and $\pi^{B+\delta}=1_{\mathring{B}+\delta}\pi$ by $\mathring{B}\neq\emptyset$. Hence 
\begin{align}
&\pi(C)=\pi\Big(C\cap\mathring{B}\Big)=\pi^B(C), \notag\\
&\pi(C+\delta)=\pi\Big((C+\delta)\cap\big(\mathring{B}+\delta\big)\Big)=\pi^{B+\delta}(C+\delta). 
\end{align}
By Lemma~\ref{existence.pi^B} and $(i)$ of Proposition~\ref{propeties.of.mu_B}, we also have 
\begin{align}
\pi^B(C)=&\mu_B\rbra[\Big]{\mathring{B}\cap C}-\int\varphi_B(x)\nu\rbra[\big]{x-\mathring{B}\cap C} \cd x\notag\\
=&\mu_{B+\delta}\rbra[\Big]{\big(\mathring{B}+\delta\big)\cap (C+\delta)}-\int\varphi_{B+\delta}(x+\delta)\nu\rbra[\Big]{x+\delta-\big(\mathring{B}+\delta\big)\cap (C+\delta)} \cd x\notag\\
=&\pi^{B+\delta}(C+\delta).
\end{align}
Thus we obtain $\pi(C)=\pi(C+\delta)$ for any nonempty compact set $C$ and $\delta\in\mathbb{R}$. This implies that $\pi$ is invariant under shifts. Since $\pi$ is a locally finite measure on $\mathbb{R}$ by Eq.~\eqref{sigma.finite.pi}, we see that $\pi$ is a Haar measure if $\pi\neq0$. Hence by Haar's theorem (see, e.g.,~\cite[Theorem 3.8]{Kallenberg}), if $\pi\neq 0$, then there exists a constant $\kappa\ge0$ such that $\pi=\kappa \Leb$. Set $\kappa=0$ if $\pi=0$. Moreover, for any compact set $B$ with $\mathring{B}\neq\emptyset$, it holds that 
\begin{align}
\pi^B(\cd y)=1_{\mathring{B}}(y)\pi(\cd y)=\kappa1_{\mathring{B}}(y) \Leb(\cd y). 
\end{align}
In the recurrent case, by Lemma~\ref{existence.pi^B} we have $\pi^B\equiv0$ for every compact set $B$ with $\mathring{B}\neq\emptyset$, hence we obtain $\pi\equiv0$ by the definition of $\pi$ (Eq.~\eqref{definition.pi}) and then $\kappa=0$.
\end{proof}
Now let us return to the proof of Theorem~\ref{Thm.main.density}.
\begin{proof}[Proof of Theorem~\ref{Thm.main.density}]
Let $\kappa\ge0$ be the constant defined in Lemma~\ref{structure.pi^B}. Then for a compact set $B\subset\mathbb{R}$ with $\mathring{B}\neq\emptyset$ and $C\subset\mathring{B}$, we have 
\begin{align}
\mu_B(C)-\int\varphi_B(x)\nu(x-C)\cd x = \pi^B(C) = \int_C\kappa\cd x.
\end{align}
Thus 
\begin{align}
\mu_B(C)=&\int_C\kappa\cd x+\int\varphi_B(x)\nu(x-C)\cd x 
\notag\\
=&\int_C\kappa\cd x+\int\varphi_B(x)\rbra[\bigg]{\int 1_C(x-y)\nu(\cd y)}\cd x \notag\\
=& \int_C\kappa\cd x + \int \rbra[\bigg]{\int\varphi_B(x+y)1_C(x)\cd x}\nu(\cd y)\notag\\
=&\int_C\rbra[\bigg]{\kappa + \int \varphi_B(x+y)\nu(\cd y)}\cd x.
\end{align}
By Lemma~\ref{structure.pi^B}, we obtain $\kappa=0$ in the recurrent case. In the transient case, we have by Eq.~\eqref{transient.for.kappa=0} that 
\begin{align}
1\ge\mathbb{P}\rbra{T_{[-n,\,n]}<\infty}=\frac{1}{r_0(0)}\int r_0(y)\mu_{[-n,\,n]}(\cd y)\ge\frac{\kappa}{r_0(0)}\int_{-n}^n r_0(y)\cd y
\end{align}
for any $n\in\mathbb{N}$. Hence $\kappa>0$ implies that 
\begin{align}
1\ge \frac{\kappa}{r_0(0)}\int_{-\infty}^\infty r_0(y)\cd y=\frac{\kappa}{r_0(0)}\mathbb{P}\sbra[\bigg]{\int_0^\infty \bfone_{\mathbb{R}}(X_t)\cd t}=\infty.
\end{align}
This leads to a contradiction. Hence $\kappa=0$ in the transient case. This completes the proof.
\end{proof}

\section{Proof of Theorem~\ref{Thm.character.by.h}}\label{Proof.of.character}
It is assumed throughout this section that~\ref{ass.A} holds. Recall that $\cA$ denotes the generator of $X$ and $\mathcal{D}(\cA)=R_1(C_0)$ denotes the domain of $\cA$ and $E=\cbra[\big]{f\in\mathcal{D}(\cA):\,f,\,\cA f\in L^1}$. By considering Dynkin's formula (see Proposition~\ref{Dynkin.formula}) and Proposition~\ref{mu_B.mu_D}, we have the following result. 
\begin{Prop}\label{difference.mu_B_i.A.1}
Let $B_1$, $B_2$ be nonempty compact subsets of $\mathbb{R}$. Then for $f\in \hat{E}$, it holds that
\begin{align}
\int f(y)\mu_{B_1}(\cd y) - \int f(y)\mu_{B_2}(\cd y)=\int \rbra[\big]{\varphi_{B_1}(y)-\varphi_{B_2}(y)}\hat{\cA}f(y)\cd y. \label{difference.mu_B_i.A}
\end{align}
\end{Prop}
\begin{proof}
Let $D\coloneqq B_1\cup B_2$ and $f\in \hat{E}$. Then by Proposition~\ref{mu_B.mu_D},~\ref{Prop.g_B} and~\ref{Dynkin.formula}, we have
\begin{align}
\int f(y)\mu_{B_1}(\cd y)=& \int \hat{\mathbb{P}}_x\sbra[\big]{f\rbra[\big]{X_{T_{B_1}}};\,T_{B_1}<\infty}\mu_D(\cd x)\notag\\
=&\int f(x)\mu_D(\cd x)+ \int \rbra[\bigg]{\int \hat{g}_{B_1}(x,\,y) \hat{\cA}f(y)\cd y}\mu_D(\cd x)\notag\\
=&\int f(x)\mu_D(\cd x)+\int \rbra[\big]{\varphi_{B_1}(y)-\varphi_{D}(y)}\hat{\cA}f(y)(\cd y).
\end{align}
Similar equations also hold for $B_2$. Now by taking the difference, we obtain the desired equation. 
\end{proof}
\begin{Eg}\label{Eg.H}
\begin{enumerate}
\item 
By setting $B_2=\cbra{b}\subset B_1$ in Eq.~\eqref{difference.mu_B_i.A.1}, we obtain $(i)$ of Theorem~\ref{convergence.of.mu_B}. 
\item 
For $B_1=\cbra{a}$, $B_2=\cbra{b}$ with $a\neq b$ and $f\in \hat{E}$, we have 
\begin{align}
f(a)-f(b)=\int\rbra[\big]{h(y-a)-h(y-b)}\hat{\cA}f(y)\cd y.\label{inverse.A}
\end{align}
\end{enumerate}
\end{Eg}
Eq.~\eqref{inverse.A} is the key equation in the proof of Theorem~\ref{Thm.character.by.h}. For $f\in L^1$, we define the following operators for $y\in\mathbb{R}$:
\begin{align}
H_q^yf(x)\coloneqq\int \rbra[\big]{h_q(z-\rbra{x+y})-h_q(z-x)}f(z)\cd z,\quad \text{where $q>0$, $x\in\mathbb{R}$},
\end{align}
and,
\begin{align}
H^yf(x)\coloneqq\int \rbra[\big]{h(z-\rbra{x+y})-h(z-x)}f(z)\cd z,\quad \text{where $x\in\mathbb{R}$}. \label{define.H}
\end{align}
\begin{Lem}\label{operator.H.H_q}
Let $f\in L^1$. The following assertions hold.
\begin{enumerate}
\item
The functions $H_q^yf(x)$ and $H^yf(x)$ are well-defined and finite for $x$, $y\in\mathbb{R}$, $q>0$. In particular, for $y\in\mathbb{R}$, there exists a constant $M>0$ such that 
\begin{align}
\sup_{x\in\mathbb{R}}\abs[\big]{H^yf(x)}\le M,\quad\text{and}\quad\sup_{x\in\mathbb{R}}\abs[\big]{H_q^yf(x)}\le M\quad\text{for $q>0$}.
\end{align}
\item 
Let $q>0$. The functions $H^yf$, $H_q^yf$ are both bounded continuous functions for $y\in\mathbb{R}$. Moreover, $(x,\,y)\mapsto H^yf$ and $(x,\,y)\mapsto H_q^yf$ are both continuous functions.
\item
For every $x$, $y\in\mathbb{R}$, it holds that $H_q^yf(x)\rightarrow H^yf(x)$ as $q\rightarrow0+$.
\end{enumerate}
\end{Lem}
\begin{proof}
Let $h_0=h$ and $K$ be a compact set. For $f\in L^1$ and $z\in\mathbb{R}$ and $q\ge0$, we have
\begin{align}
\sup_{x\in\mathbb{R},\,y\in K}\abs[\big]{\rbra[\big]{h_q(z-(x+y))-h_q(z-x)}f(z)}\le& \sup_{y\in K}\abs[\big]{h_q(-y)+h_q(y)}\abs[\big]{f(z)}\notag\\
\le& C_h\sup_{y\in K}\rbra[\big]{y^2+1}\abs[\big]{f(z)}\label{bdd.ev.of.Hf}
\end{align}
by Lemma~\ref{bdd.of.h} and the subadditivity of $h_q$, $q\ge0$. Here the constant $C_h>0$ is defined by Lemma~\ref{bdd.of.h}. Hence, $(i)$ holds with $M=C_h(y^2+1)(1+\int\abs{f(z)}\cd z)$ since $f\in L^1$. 
Now we obtain $(ii)$ and $(iii)$ from the dominated convergence theorem and Eq.~\eqref{bdd.ev.of.Hf}. 
\end{proof}
Recall that $\mathcal{S}$ denotes the class of rapidly decreasing functions on $\mathbb{R}$ and $\mathcal{F}f(\lambda)=\int \ce^{\ci\lambda x}f(x)\cd x$ denotes the Fourier transform for $f\in L^1$. The following Lemma states that the operator $H^y$ is injective on $C_0\cap L^1$. 
\begin{Lem}\label{injection.H}
If $f_1$, $f_2\in C_0\cap L^1$ satisfy $H^yf_1=H^yf_2$ for some $y\neq0$, then $f_1=f_2$. 
\end{Lem}
\begin{proof}
Let $f\in C_0\cap L^1$. Note that for $y\in\mathbb{R}$, by Lemma~\ref{operator.H.H_q} we have 
\begin{align}
\int H_q^yf(x)\zeta(x)\cd x \rightarrow \int H^yf(x)\zeta(x)\cd x \quad\text{as $q\rightarrow0+$},
\end{align}
where $\zeta\in\mathcal{S}$. Also note that 
\begin{align}
H_q^yf(x)=\int \rbra[\big]{r_q(x-z)-r_q(x+y-z)}f(z)\cd z
= \hat{R}_qf(x)-\hat{R}_qf(x+y).
\end{align}
The right hand side is integrable in $x\in\mathbb{R}$ for $q>0$ since $f\in L^1$ and
\begin{align}
\int \hat{R}_q\abs{f}(x+y)\cd x =& \hat{\mathbb{P}}\sbra[\bigg]{\int_0^\infty \ce^{-qt}\rbra[\Big]{\int \abs{f(X_t+x+y)}\cd x}\cd t}\notag\\
=&\frac{1}{q}\int \abs[\big]{f(x)}\cd x <\infty \quad \text{for $y\in\mathbb{R}$}.\label{integrable.R_qlfl}
\end{align}
Hence, for $q>0$ and $y\in\mathbb{R}$, the Fourier transform of $H_q^yf$ exists. Now, by Eq.~\eqref{integrable.R_qlfl} and Fubini's theorem, we have
\begin{align}
\mathcal{F}\sbra[\big]{H_q^yf}(\lambda)=&\rbra[\big]{1-\ce^{-\ci y\lambda}}\int \ce^{i\lambda x} \hat{R}_qf(x)\cd x\notag\\
=&\rbra[\big]{1-\ce^{-\ci y\lambda}}\int_0^\infty \ce^{-qt}\hat{\mathbb{P}}\sbra[\Big]{\ce^{-\ci\lambda X_t}}\cd t\cdot \mathcal{F}f(\lambda)\notag\\
=&\frac{1-\ce^{-\ci y\lambda}}{q+\varPsi(\lambda)}\mathcal{F}f(\lambda),
\end{align}
where $q>0$ and $\lambda$, $y\in\mathbb{R}$. Hence for $\zeta\in\mathcal{S}$, we have 
\begin{align}
\int H^yf(\lambda)\mathcal{F}\zeta(\lambda)\cd \lambda=&\lim_{q\rightarrow0+}\int H_q^yf(\lambda)\mathcal{F}\zeta(\lambda)\cd \lambda \notag\\
=& \lim_{q\rightarrow0+}\int \mathcal{F}\sbra[\big]{H_q^yf}(\lambda)\zeta(\lambda)\cd \lambda \notag\\
=&\lim_{q\rightarrow0+}\int \frac{1-\ce^{-\ci y\lambda}}{q+\varPsi(\lambda)}\mathcal{F}f(\lambda)\zeta(\lambda)\cd \lambda.\label{limit.fourier.H}
\end{align}
Note that, by $(iii)$ of Proposition~\ref{Prop.r_q}, we have $\frac{1}{\abs{q+\varPsi(\lambda)}}\le\frac{1}{\abs{\varPsi(\lambda)}}$. Hence, for $y\in\mathbb{R}$ and $\zeta\in\mathcal{S}$ and $f\in L^1$, we obtain
\begin{align}
&\abs[\bigg]{\frac{1-\ce^{-\ci y\lambda}}{q+\varPsi(\lambda)}\lambda\mathcal{F}f(\lambda)\zeta(\lambda)}\le\frac{2}{\abs{\varPsi(\lambda)}} \sup_{z\in\mathbb{R}}\abs{z\zeta(z)} \int \abs{f(x)}\cd x,\notag\\
&\abs[\bigg]{\frac{1-\ce^{-\ci y\lambda}}{q+\varPsi(\lambda)}\lambda\mathcal{F}f(\lambda)\zeta(\lambda)}\le\frac{\lambda^2}{\abs{\varPsi(\lambda)}}  \abs{y}\norm[\big]{\zeta}_\infty \int \abs{f(x)}\cd x.
\end{align}
Hence for $y\in\mathbb{R}$ and $f\in L^1$ and $\zeta\in\mathcal{S}$, 
there exists $c_0>0$ such that 
\begin{align}
\abs[\bigg]{\frac{1-\ce^{-\ci y\lambda}}{q+\varPsi(\lambda)}\lambda\mathcal{F}f(\lambda)\zeta(\lambda)}\le c_0 \frac{1\land \lambda^2}{\abs{\varPsi(\lambda)}}. \label{integrable.01}
\end{align}
Again by $(iii)$ of Proposition~\ref{Prop.r_q}, we see that the right hand side of Eq.~\eqref{integrable.01} is integrable in $\lambda\in\mathbb{R}$. Hence, by Eq.~\eqref{limit.fourier.H} and the dominated convergence theorem, we see that, for $\xi(x)=x\zeta(x)$, $x\in\mathbb{R}$, where $\zeta\in\mathcal{S}$, we have
\begin{align}
\int H^yf(\lambda)\mathcal{F}\xi(\lambda)\cd \lambda
=&\lim_{q\rightarrow0+}\int \frac{1-\ce^{-\ci y\lambda}}{q+\varPsi(\lambda)}\mathcal{F}f(\lambda)\lambda\zeta(\lambda)\cd \lambda\notag\\
=& \int\frac{1-\ce^{-\ci y\lambda}}{\varPsi(\lambda)}\mathcal{F}f(\lambda)\lambda\zeta(\lambda)\cd \lambda.\label{fourier.trans.H}
\end{align}
Let $f_1$, $f_2\in C_0\cap L^1$ and $y\in\mathbb{R}\backslash\cbra{0}$ satisfy $H^yf_1=H^yf_2$. Let $f=f_1-f_2$. To prove Lemma~\ref{injection.H}, it is enough to show that $f\equiv0$. Note that the left hand side of Eq.~\eqref{fourier.trans.H} equals $0$ for any $\zeta\in\mathcal{S}$. 
Note that the integrand in the right hand side of Eq.~\eqref{fourier.trans.H} is continuous on $\mathbb{R}\backslash\cbra{0}$. 
Consider the bump function
\begin{align}
\zeta_{(a,\,b)}(\lambda)=
\begin{cases}
\exp\rbra[\Big]{-\frac{1}{(\lambda-a)(b-\lambda)}},\quad&\text{$\lambda\in(a,\,b)$},\\
0,\quad&\text{otherwise},
\end{cases}
\end{align}
where $a$, $b\in\mathbb{R}$ with $a<b$. Note that $\zeta_{(a,\,b)}\in\mathcal{S}$ and $\supp\zeta_{(a,\,b)}=[a,\,b]$. By substituting $\zeta=\zeta_{(a,\,b)}$ into Eq.~\eqref{fourier.trans.H} for suitable $a$, $b\in\mathbb{R}$ with $[a,\,b]\subset\mathbb{R}\backslash\cbra{0}$, we obtain 
\begin{align}
\frac{1-\ce^{-\ci y\lambda}}{\varPsi(\lambda)}\mathcal{F}f(\lambda)\lambda = 0, \quad \lambda\in\mathbb{R}\backslash\cbra{0}. 
\end{align}
Since $y\neq0$ and $\varPsi(\lambda)\neq0$ for $\lambda\neq0$ (see Proposition~\ref{Prop.r_q}), we have $\mathcal{F}f=0$ almost everywhere. Noting that $\mathcal{F}f$ is continuous, we see $\mathcal{F}f\equiv0$. This completes the proof. 
\end{proof}
Now let us give the proof of Theorem~\ref{Thm.character.by.h}. 
\begin{proof}[Proof of Theorem~\ref{Thm.character.by.h}]
Denote by $\cA_X$ and $\cA_Y$ the generators of L\'{e}vy processes $X$ and $Y$, respectively. Assume that $h_X=h_Y$, where $h_X$ and $h_Y$ is the renormalized zero resolvents of $X$ and $Y$, respectively. Then, by $(ii)$ of Example~\ref{Eg.H}, the operators $H^y$, $y\in\mathbb{R}$, which are defined in Eq.~\eqref{define.H} for $h=h_X=h_Y$, satisfy 
\begin{align}
H^y\big[\hat{\cA_X}f\big](x)=f(x+y)-f(x)=H^y\big[\hat{\cA_Y}f\big](x),
\end{align}
where $f\in\mathcal{S}\subset \hat{E}_X\cap\hat{E}_Y$ and $x$, $y\in\mathbb{R}$. Note that $\hat{\cA}_Xf$, $\hat{\cA}_Yf\in C_0\cap L^1$ for $f\in\mathcal{S}$. Hence we have
\begin{align}
\hat{\cA_X}f=\hat{\cA_Y}f \quad\text{for $f\in\mathcal{S}$}
\end{align}
by Lemma~\ref{injection.H}. Since this implies $\hat{X}\overset{d}{=}\hat{Y}$ (see $(ii)$ of Lemma~\ref{A_X=A_Y.hA}), we obtain $X\overset{d}{=}Y$. This completes the proof.
\end{proof}
\begin{Eg}
Let us consider the case when $h$ has the following scaling property:
\begin{align}
\text{There exist $\alpha\in\mathbb{R}$ and $r>0$ with $r\neq1$ such that $h(rx)=r^{\alpha-1}h(x)$ for $x\in\mathbb{R}$.}\label{scaling.property}
\end{align}
Assume that the L\'{e}vy process $X$ satisfies~\ref{ass.A} and the renormalized zero resolvent of $X$, denoted by $h_X$, has the scaling property~\eqref{scaling.property}. Let $Y_t\coloneqq rX_{r^{-\alpha}t}$, $t\ge0$. Then $Y$ is a L\'{e}vy process, and the corresponding characteristic exponent, denoted by $\varPsi_Y$, satisfies
\begin{align}
\varPsi_{Y}(\lambda)=r^{-\alpha}\varPsi_X(r\lambda), \quad \lambda\in\mathbb{R},
\end{align}
where $\varPsi_X$ denotes the characteristic exponent of $X$. Note that, by
\begin{align}
\int \frac{1}{\abs[\big]{q+\varPsi_Y(\lambda)}}\cd \lambda
=r^{\alpha-1}\int \frac{1}{\abs[\big]{qr^{\alpha}+\varPsi_X(\lambda)}}\cd \lambda,\quad q>0,
\end{align}
we see that $Y$ satisfies~\ref{ass.A}. Also note that, for $q>0$, $x\in\mathbb{R}$, the renormalized zero resolvent of $Y$, denoted by $h_Y$, satisfies
\begin{align}
h_Y(rx)=&\lim_{q\rightarrow0+}\frac{1}{2\pi}\int \frac{1-\ce^{\ci \lambda rx}}{q+\varPsi_Y(\lambda)}\cd \lambda \notag\\
= &\,\,r^{\alpha-1}\lim_{q\rightarrow0+}\frac{1}{2\pi}\int \frac{1-\ce^{\ci \lambda x}}{qr^{\alpha}+\varPsi_X(\lambda)}\cd \lambda\notag\\
=&\,\,r^{\alpha-1}h_X(x).
\end{align}
Hence $h_Y(rx)=r^{\alpha-1}h_X(x)=h_X(rx)$ holds for $x\in\mathbb{R}$. By Theorem~\ref{Thm.character.by.h}, we obtain $(Y_t)_{t\ge0}= (rX_{r^{-\alpha}t})_{t\ge0}\overset{d}{=}(X_t)_{t\ge0}$, that is, $X$ is a strictly $\alpha$-semi-stable L\'{e}vy process. Hence, the following holds: 
Under Assumption~\ref{ass.A}, the renormalized zero resolvent has the scaling property~\eqref{scaling.property} if and only if the L\'{e}vy process is strictly semi-stable.
\end{Eg}
As another application of Proposition~\ref{difference.mu_B_i.A}, we have the following result. 
\begin{Cor}\label{weak.P_x}
Assume that $X$ is recurrent as well as $\mathbb{P}\sbra[\big]{\abs{X_1}}<\infty$ and $\mathbb{P}\sbra[\big]{\abs{X_1}^2}=\infty$. Then for any nonempty compact set $B$, the following weak convergence holds:
\begin{align}
\mathbb{P}_x\rbra[\big]{X_{T_B}\in\cdot}\overset{w}{\longrightarrow}\hat{\mu}_B \quad\text{as $\abs{x}\rightarrow\infty$}.
\end{align}
\end{Cor}
\begin{proof}
Note that $\mathbb{P}\sbra[\big]{\abs{X_1}^2}=\infty$ implies $\lim_{\abs{y}\rightarrow\infty}g_B(x,\,y)=\varphi_B(x)$ for $x\in\mathbb{R}$ by $(iii)$ of Proposition~\ref{Prop.g_B}. Also note that $\mathbb{P}_x\rbra[\big]{T_B<\infty}=1-r_0(0)^{-1}\varphi_B(x)=1$ and 
\begin{align}
\varphi_B(x)=h(x-z)-\mathbb{P}_x\sbra[\big]{h\rbra[\big]{X_{T_B}-z}}\le h(x-z), \quad x\in\mathbb{R},\,\,z\in B.
\end{align}
By Proposition~\ref{expression.of.g_B} and Eq.\eqref{symmetric.g_B} we have
\begin{align}
g_B(x,\,y)=&\hat{g}_B(y,\,x)\notag\\
=&\hat{h}(y-z)-\hat{h}(y-x)+\hat{\mathbb{P}}_y\sbra[\Big]{\hat{h}\rbra[\big]{X_{T_B}-x}-\hat{h}\rbra[\big]{X_{T_B}-z}}\notag\\
\le& h(x-z)+h(z-x), \quad x,\,\,y\in\mathbb{R},\,\,z\in B.
\end{align}
Let $f\in\mathcal{S}$. By $(iii)$ of Lemma~\ref{A_X=A_Y.hA} we have $\int \abs[\big]{x\hat{\cA}f(x)}\cd x<\infty$. Also note that $\lim_{\abs{x}\rightarrow\infty}\frac{h(x)}{\abs{x}}=0$ holds by $(iv)$ of Proposition~\ref{Prop.h}. Hence we obtain 
\begin{align}
\int \rbra[\big]{h(x-z)+h(z-x)}\abs[\big]{\hat{\cA}f(x)}\cd x <\infty,\quad x,\,\,z\in\mathbb{R}.
\end{align}
Thus $\int \varphi_B(x)\abs[\big]{\hat{\cA}f(x)}\cd x<\infty$. Now we can apply Proposition~\ref{Dynkin.formula} and the dominated convergence theorem to obtain
\begin{align}
\int \varphi_B(x)\hat{\cA}f(x)\cd x =& \lim_{\abs{y}\rightarrow\infty}\int \hat{g}_B(y,\,x)\hat{\cA}f(x)\cd x\notag\\
=&\lim_{\abs{y}\rightarrow\infty} \rbra[\Big]{\hat{\mathbb{P}}_y\sbra[\big]{f(X_{T_B})}-f(y)}\notag\\
=&\lim_{\abs{y}\rightarrow\infty} \hat{\mathbb{P}}_y\sbra[\big]{f(X_{T_B})}.
\end{align}
On the other hand, if we take $D_n=[-n,\,n]$, $n\in\mathbb{N}$, then we have by Lemma~\ref{existence.pi^B} that $\mu_{D_n}\rbra[\Big]{\mathring{K}}\rightarrow 0$ as $n\rightarrow\infty$ for every compact set $K$. Note that the set $F_\epsilon\coloneqq\cbra[\big]{x\in\mathbb{R}:\,\abs{f(x)}\ge \epsilon}$ is compact for $f\in\mathcal{S}$ and $\epsilon>0$. Also note that $F_{2\epsilon}\subset \mathring{F}_\epsilon$ for $\epsilon>0$. Hence we have
\begin{align}
\int f(x)\mu_{D_n}(\cd x)\rightarrow0\quad\text{as $n\rightarrow\infty$}, 
\end{align}
which can be justified by 
\begin{align}
\limsup_{n\rightarrow\infty}\int \abs{f(x)}\mu_{D_n}(\cd x)=&\,\limsup_{n\rightarrow\infty}\rbra[\bigg]{\int_{F_{2\epsilon}}\abs{f(x)}\mu_{D_n}(\cd x) + \int_{F_{2\epsilon}{}^c}\abs{f(x)}\mu_{D_n}(\cd x)}\notag\\
\le&\,\, \norm[\big]{f}_\infty \limsup_{n\rightarrow\infty}\mu_{D_n}\Big(\mathring{F}_\epsilon\Big) + 2\epsilon =  2\epsilon, \quad\text{$\epsilon>0$}.
\end{align}
Note that $\varphi_{D_n}(x)\le h(d(x,\,D_n))+h(-d(x,\,D_n))\rightarrow 0$ holds as $n\rightarrow\infty$. Hence by Proposition~\ref{difference.mu_B_i.A} and the dominated convergence theorem we have 
\begin{align}
\int f(x)\mu_B(\cd x)=&\int f(x)\mu_B(\cd x)-\lim_{n\rightarrow\infty}\int f(x)\mu_{D_n}(\cd x)\notag\\
=&\lim_{n\rightarrow\infty}\int\rbra[\big]{\varphi_B(x)-\varphi_{D_n}(x)}\hat{\cA}f(x)\cd x\notag\\
=&\int\varphi_B(x)\hat{\cA}f(x)\cd x \quad \text{for $f\in\mathcal{S}$.}
\end{align}
Thus we conclude that 
\begin{align}
\int f(x)\mu_B(\cd x)=\lim_{\abs{y}\rightarrow\infty} \hat{\mathbb{P}}_y\sbra[\big]{f(X_{T_B})} \quad \text{for $f\in\mathcal{S}$.}
\end{align}
Noting that all the measures $\hat{\mathbb{P}}_x\rbra[\big]{X_{T_B}\in\cdot}$, $x\in\mathbb{R}$ and $\mu_B$ are concentrated on the compact set $B$ and are probability measures, we finally obtain 
\begin{align}
\hat{\mathbb{P}}_x\rbra[\big]{X_{T_B}\in\cdot}\overset{w}{\longrightarrow}\mu_B\quad\text{as $\abs{x}\rightarrow\infty$}.
\end{align} 
by Lemma~\ref{weak.convergence.criteria}. The desired result can be implied by replacing $X$ with $\hat{X}$. 
\end{proof}

\bibliographystyle{plain}

\end{document}